\documentclass{article}
\usepackage[utf8]{inputenc}
\usepackage[T1]{fontenc}
\usepackage{palatino}
\usepackage{amsthm, amsfonts, amssymb}
\usepackage{stmaryrd}
\usepackage{enumitem}
\usepackage[a4paper, margin={3cm, 2cm}]{geometry}
\usepackage{mathtools}
\usepackage[thmtools-compat]{keytheorems}
\usepackage{titlesec}
\usepackage[dvipsnames]{xcolor}
\colorlet{myblue}{blue!40!gray}
\usepackage{bookmark}
\hypersetup{citecolor=RoyalBlue, linkcolor=BrickRed, naturalnames}
\usepackage[ocgcolorlinks]{ocgx2}
\usepackage{zref-clever, cite}
\usepackage{tikz-cd}
\mathtoolsset{showonlyrefs,showmanualtags}
\zcsetup{nameinlink,capfirst,namesep={\space}}
\usepackage[skip=1ex plus .25ex, indent]{parskip}

\numberwithin{equation}{section}
\renewkeytheoremstyle{plain}{spaceabove=1ex, spacebelow=1ex}
\renewkeytheoremstyle{definition}{spaceabove=1ex, spacebelow=1ex, bodyfont=\normalfont}
\declaretheorem[numberwithin=section]{theorem}
\declaretheorem[sibling=theorem]{proposition, lemma, corollary}
\declaretheorem[sibling=theorem, style=definition]{definition, example, counterexample, remark, fact, claim}

\usepackage[scr=boondox, cal=boondox]{mathalfa}

\DeclareMathOperator{\Aus}{{{\bf \operatorname{\mathbf{Aus}}}}}
\DeclareMathOperator{\Bas}{{{\bf \operatorname{\mathbf{Bas}}}}}
\DeclareMathOperator{\Set}{{{\bf \operatorname{\mathbf{Set}}}}}
\DeclareMathOperator{\Cat}{{{\bf \operatorname{\mathbf{Cat}}}}}
\DeclareMathOperator{\Vect}{{{\bf \operatorname{\mathbf{Vect}}}}}

\def\CatA{{\mathscr{A}}}
\def\CatB{{\mathscr{B}}}
\def\CatC{{\mathscr{C}}}
\def\CatD{{\mathscr{D}}}

\DeclareMathOperator{\Hom}{Hom}
\DeclareMathOperator{\Loc}{Loc}
\newcommand{\id}{\mathinner{\mathrm{id}}}
\newcommand{\op}{\mathrm{op}}

\newcommand\NN{{\mathbb{N}}}
\newcommand\RR{{\mathbb{R}}}
\newcommand\CC{{\mathbb{C}}}

\newcommand\C{{\operatorname{C}}}

\newcommand{\kk}{{\Bbbk}} 

\newlength{\dhatheight}

\newcommand{\N}{\mathbb{N}}
\newcommand{\R}{\mathbb{R}}

\newcommand{\LB}[1][\cdot \hspace{1pt} , \cdot]{[\hspace{1pt} #1 \hspace{1pt} ]}

\usepackage{todonotes}
\begin{document}
\title{Categorical locality}
\author{E. Herscovich\footnote{ETH Zurich, \href{mailto:stanislas.herscovich@ethz.ch}{stanislas.herscovich@ethz.ch}}, S. Paycha\footnote{Potsdam University, Germany,
\href{mailto:paycha@math.uni-potsdam.de}{paycha@math.uni-potsdam.de}}, A. Schmeding\footnote{NTNU Trondheim, Norway,
\href{mailto:alexander.schmeding@ntnu.no}{alexander.schmeding@ntnu.no}}, and N. Tapia\footnote{WIAS \& HU Berlin, Germany, \href{mailto:tapia@wias-berlin.de}{tapia@wias-berlin.de} }}
\date{December 4, 2026}

\maketitle
                                                     
\hrulefill
\begin{abstract} 
  The "locality" framework enhances the working mathematician categories such as
  that of sets, vector spaces to a locality category involving a locality
  relation. We introduce a categorical notion of locality in symmetric monoidal
  categories by modelling locality relations as symmetric subobjects of a tensor
  square. This construction yields a symmetric monoidal
  category of localities. We use this framework to compare categorical
  locality vector spaces with the set-based locality vector spaces appearing in
  the literature. Further, the failure of linearity of locality morphisms is
  investigated. This leads to the construction of a locality-enriched ambient
  category. Finally, we exhibit an obstruction to antisymmetrisation by proving
  that the classical commutator construction does not, in general, define a
  functor from associative algebra objects to locality Lie algebras.
\end{abstract}

\textbf{Mathematics subject classification 2020:} 18M05 (Primary); 18A40, 18A32, 18D20 (Secondary)

\textbf{Keywords:} locality structures, symmetric monoidal categories, tensor
categories, enriched categories, monoidal adjunctions, locality vector spaces.

\hrulefill

\tableofcontents

\section{Introduction} 
Throughout mathematics and mathematical physics, situations in which only
certain pairs of objects can be multiplied or composed are commonplace. This
typically arises in the context of singularities, for instance when multiplying
distributions and only considering the product of those whose wavefront sets are
relatively well positioned. Orthogonality or transversality are typical
conditions under which multiplication is permitted.  In the context of
renormalisation,  one encounters germs of meromorphic functions in several
variables with linear poles \cite{CGPZ,DPS24}. They are equipped with a
partial product applied to pairs of functions whose sets of variables span
two orthogonal spaces. Such conditions, which single out pairs that can be
multiplied or composed, are captured in what we call \emph{locality structures},
namely symmetric relations on sets and vector spaces \cite{CGPZ,CFLP25,GPZ,GPZ2}.

The aim of the present article is to recast locality in a genuinely categorical
framework. Our basic observation is that, in a symmetric monoidal category
$\CatC$, a locality relation on an object $X$ should be
regarded as a symmetric subobject
\[ T_X \hookrightarrow X\otimes X. \]
This leads naturally to a category $\Loc(\CatC)$ whose objects are categorical
localities and whose morphisms are precisely those morphisms whose tensor
squares preserve the prescribed locality data. This viewpoint simultaneously
recovers locality sets, categorical locality vector spaces, and a number of
examples arising in analysis and geometry. More importantly, it allows locality
structures to be studied using standard categorical constructions. Categorical
localities may be viewed as a restricted form of symmetric internal relation. In
this sense, the present construction is related to the theory of internal
relations \cite{relcat84} and allegories \cite{FaS90}, although locality
relations are used here to define classes of admissible morphisms rather than
serving as morphisms themselves. Further, a similar idea was explored in
\cite{JaL05}. The resulting notion of relations in monoidal categories is more
general and leads to a conceptually different category.

The first main result, \zcref{prop:tensor} identifies an intrinsic monoidal
structure on the locality category.

\begin{theorem}[store=thmA, manual-num=A, label=thmA]
  Let $\CatC$ be a symmetric monoidal category such that tensor products of
  monomorphisms are monomorphisms. Then the locality category $\Loc(\CatC)$
  carries a canonical symmetric monoidal structure induced by that of $\CatC$.
\end{theorem}

This yields a categorical construction of a tensor product of localities. We
refer to \cite{CFLP25} for earlier work on tensor products in the locality
setting. In contrast with \cite{CFLP25}, here the tensor product is not
restricted to independent pairs.

The categorical formulation furthermore behaves functorially with respect to
monoidal constructions:

\begin{theorem}[store=thmB, note={Functoriality and adjunction lifting},
  manual-num=B, label=thmB]
 Strong symmetric monoidal functors preserving monomorphisms induce functors
 between locality categories. Moreover, under appropriate assumptions,
 symmetric monoidal adjunctions lift to adjunctions between the corresponding
 locality categories.
\end{theorem}
 
This yields a comparison between the categorical locality vector spaces
introduced in this article and the set-based locality vector spaces appearing
in previous approaches to locality  structures. We construct an adjunction
\[
  L_\beta\colon {}_\kk\mathbf{LocVect} \dashv \Loc(_\kk\Vect) :R_\beta
\]
between set-based locality vector spaces and categorical locality vector
spaces. The corresponding Auslander and Bass classes (cf. \cite{MR1921816})
describe precisely the objects for which the two locality constructions agree. 

The categorical perspective also reveals a phenomenon that is largely invisible
in the set-based setting. Even when the ambient category is $\kk$-linear,
locality morphisms are generally not closed under addition. Consequently
locality categories fail, in general, to inherit the linear enrichment of the
ambient category. To measure this defect we introduce a notion of
\emph{summability} for locality morphisms and study the resulting partial linear
structure. This  naturally leads  to an ambient category whose hom-objects carry
locality structures. It is thus an enriched category in the sense of
\cite{Kelly82}, cf. \zcref{prop:ambient_locality}.

\begin{theorem}[store=thmC, note=Locality-enriched ambient category,
  manual-num=C, label=thmC]
Let $\CatC$ be a $\kk$-linear symmetric monoidal category. There exists a category
$\Loc_{\mathrm{Amb}}(\CatC)$ whose hom-objects are locality vector spaces and
which is enriched in $\Loc(_\kk\Vect)$. The original locality category
$\Loc(\CatC)$ is recovered as the category of self-local morphisms. 
\end{theorem}

The final part of the paper shows that locality imposes genuine constraints on
familiar algebraic constructions. In particular, the classical passage from
associative algebras to Lie algebras by antisymmetrisation does not survive in
general. We  thereby  obtain an obstruction to antisymmetrisation caused by the
failure of locality morphisms to be closed under addition. This prohibits a
Milnor-Moore type construction for the categorical localities in contrast with
the constructions in \cite{CFLP25} in the set-based locality setting. 

The article is organised as follows. \zcref{section:preliminaries} recalls the
required background on symmetric monoidal categories. \zcref{sect:cat-locality}
introduces categorical localities, establishes the symmetric monoidal structure
on locality categories, develops pull-back constructions, and proves the
functoriality and adjunction lifting results. \zcref{sect:locvect_comparisom}
compares-- via the adjunction $L_\beta\dashv R_\beta$--categorical locality
vector spaces with the set-based locality vector spaces 
considered in  \cite{CGPZ,CFLP25,GPZ,GPZ2}. \zcref{sect:summability} studies
summability, strong locality morphisms and the locality-enriched ambient
category. \zcref{sect:obstruction} establishes the obstruction to
antisymmetrisation.

We conclude with some perspectives. The obstruction to antisymmetrisation
established here does not rule out a Milnor--Moore type theorem altogether. In
the set-based setting, locality tensor and enveloping algebras were shown in
\cite{CFLP25} to yield such a theorem, under compatibility assumptions between
locality and multilinearity. A natural question is whether these partial
structures can be recast in categorical terms, for instance as structures
internal to $\Loc_{\mathrm{Amb}}(\CatC)$, and transported along the adjunction
$L_\beta\dashv R_\beta$. This might also clarify the role of the compatibility
assumptions. More generally, since $\Loc(\CatC)$ is symmetric monoidal, it
provides a natural setting for monoids, comonoids and Hopf algebras, as well as
for operads and props.

Another direction concerns the comparison between the two approaches to
locality. The Auslander and Bass classes of $L_\beta\dashv R_\beta$ consist of
the set-based and the categorical locality vector spaces, respectively, for
which the two constructions agree, and the adjunction restricts to an
equivalence between them. At present, membership in these classes can only be
verified directly, and it would be desirable to characterise them in terms of
the locality relation itself. In commutative algebra, classes of this kind are
detected by the vanishing of certain homology groups. Such a criterion makes
membership computable and, when it fails, measures how far an object is from
the class. This suggests developing a homological theory of locality, for
instance by working with chain complexes rather than vector spaces. In the
same spirit, one may consider a higher-categorical version of the framework, in
which the symmetry of a locality relation is required to hold only up to
coherent homotopy.

\paragraph{Acknowledgements:} We would like to thank Tony Zorman for making us
aware of the connection of categorical localities with internal relations.
Further, we are indepted to Tallak Manum and Marius Verner Bach Nielssen for
explaining the relation to the Grothendieck construction.
NT acknowledges funding by the Deutsche Forschungsgemeinschaft (DFG, German Research Foundation) – CRC/TRR 388 "Rough
Analysis, Stochastic Dynamics and Related Fields" – Project ID 516748464.

\paragraph{Tool and computational resource disclosure:}  While preparing the
manuscript we worked with standard LLM models to discuss and generate
(counter-)examples and explore categorical constructions. This led to the results in
\zcref[cap]{lem:minimal-locality,prop:commutator-forces-abelian,thm:commutator-does-not-lift}. 
  All statements and proofs were
checked by the authors, who take full responsibility for the content.

The accompanying formalization, \href{https://lab.wias-berlin.de/tapia/locality}{available online}, uses Lean 4 and Mathlib to verify the main results of \zcref{thmA,thmB,thmC}, the
comparison adjunction between set-based and categorical locality vector spaces in \zcref{la:new_adjunction}, and the
general equivalence between the Auslander and Bass classes of an adjunction in \zcref{thm:adjoints}.
We have purposely not included a formalization of any of the examples and \zcref{sect:obstruction}.

\section{Preliminaries}
\label{section:preliminaries}

In this section we briefly review the well-known notions and results of
symmetric monoidal categories as well as the basic algebraic structures within
them we will use. The main purpose is to lay the notation we will use in the
sequel. 
In the rest of the article, all categories we will consider are locally small.

\subsection{Notation}

We will denote by $\NN_{0}$ (resp., $\NN$) the set of nonnegative (resp.,
positive) integers $\{0, 1, 2, \dots \}$ (resp., $\{1, 2, \dots \}$), and given
$n', n'' \in \NN_{0}$ we denote by $\llbracket n' , n'' \rrbracket$ the set $\{
n \in \NN_{0} : n' \leq n \leq n'' \}$. 

Three standard categories will be used throughout the text: 
\begin{itemize}
\item[$\mathbf{Set}$] the category of sets with monoidal structure given by the
  Cartesian product, \item[${}_{\Bbbk}\mathbf{Vect}$] the category of $\Bbbk-$  vector spaces (over a field of characteristic $0$). Monoidal structure given
  by the algebraic tensor product (cf. \cite[Example 2.3.3]{EaGaNaO15}).
\item[$\Cat$] the $2$-category of all small categories.
\end{itemize}

To alleviate the burden of notation, and as it is widely done in the literature,
we will often commit the abuse of omitting the extra structure of an algebraic
object if this does not cause any confusion (\textit{e.g.} we will denote a
monoidal category $\CatC$ simply by the underlying class of objects and
morphisms). The reason is typically that the notation we follow for the extra
structure is obtained by simply decorating fixed symbols with the object one
mentioned (\textit{e.g.} for the case of a monoidal category $\CatC$,
$\otimes_{\CatC}$ will denote the tensor product and $\mathbf{I}_{\CatC}$ the
unit).  

\subsection{Monoidal categories}
\label{subsection:recall}

We recall some basic facts of (\textbf{\textcolor{myblue}{symmetric}})
\textbf{\textcolor{myblue}{monoidal categories}} (see \cite[Ch. XI and
XIII]{MR1321145}), which also allow us to set the notation. We assume the reader
is familiar with the basic definitions of categories (see \cite{MR0202787}, but
also \cite{MR1712872}).

\paragraph{Basic category theory} Following Mitchell \cite[p. 6]{MR0202787},
given an object $X$ of a category $\CatC$, we define a
\textbf{\textcolor{myblue}{subobject}} of $X$ to be simply a monomorphism $i
\colon Y \to X$. Two subobjects $i \colon Y \to X$ and $i'
\colon Y' \to X$ are \textbf{\textcolor{myblue}{isomorphic}} if there is
an isomorphism $f \colon Y \to Y'$ such that $i = i' \circ f$. 

Since we will typically work with subobjects, it is convenient to introduce the
\emph{slice category} \(\CatC/X\) over an object \(X\) in \(\CatC\), whose
objects are arrows \(Y\to X\) into \(X\), and whose morphisms \((Y\to
X)\longrightarrow(Y'\to X)\) are arrows \(Y\to Y'\) in \(\CatC\) such that the
triangle
\[
  \begin{tikzcd}
    Y\rar{}\dar{}&X\\
    Y'\ar[ur]&
  \end{tikzcd}
\]
commutes.

We will denote by \(\operatorname{Sub}(X)\) the full subcategory of
\(\CatC/X\) on monomorphisms into \(X\), i.e., the category of subobjects of
\(X\) in the sense defined above.

Any map \(f\colon X\to Y\) in \(\CatC\) defines a functor
\(f_!\colon\CatC/X\to\CatC/Y\) by postcomposition with \(f\):
\[
  f_!(A\to X)\coloneqq A\to X\stackrel{f}{\to} Y.
\]
It acts as the identity on morphisms as the diagram
\[
  \begin{tikzcd}
    A\dar{}\rar{}&X\rar{f}&Y\\
    A'\ar[ur]&&
  \end{tikzcd}
\]
always commutes whenever the triangle commutes.

\begin{definition}[note=Restriction, label=def:restr]
Given a morphism $f \colon X \to Y$ and subobjects
$i\in\operatorname{Sub}(X)$, \(j\in\operatorname{Sub}(Y)\) we say that
\textbf{\textcolor{myblue}{$f$ restricts to $i$ and $j$}} if there exists a
(necessarily unique) morphism $f_!(i)\longrightarrow j$.
In the situation when \(Y=X\) and \(j=i\) we simply say that \(f\) restricts to
\(i\).
\end{definition}

Put plainly, if \(i\colon X'\hookrightarrow X\) and \(j\colon Y'\hookrightarrow
Y\) are given subobjects, there exists a (necessarily unique) morphism
\(f'\colon X'\to Y'\) such that the square
\[
  \begin{tikzcd}
    X'\ar[d,"f'"']\rar[hook]{i}&X\dar{f}\\
    Y'\rar[hook]{j}&Y
  \end{tikzcd}
\]
commutes. When describing the property in terms of the sources of \(i\) and
\(j\), we say that \(f\) restricts to \(X'\) and \(Y'\) and we write
\(f|_{X'}^{Y'}\coloneqq f'\) for the restriction.

\paragraph{Intersections and unions of subobjects.} We further refer the reader to  \cite[p.10]{MR0202787}, for the notion of \textbf{\textcolor{myblue}{intersection}} of a family of subobjects of an object $X$, \cite[p.11]{MR0202787}, for the notion of \textbf{\textcolor{myblue}{union}} of a family of subobjects of an object $X$, and to 
\cite[p.12]{MR0202787}, for the notion of \textbf{\textcolor{myblue}{image}} of a morphism. 
Recall that  a category  $\CatC$ is complete (resp. finitely complete), if  for all (resp. finite) diagram schemes in $\CatC$ there is a limit. A complete (resp. finitely complete) category  $\CatC$  has (resp. pull-backs)  intersections and products   (see \cite[Prop. II.2.3]{MR0202787}). Similarly, there is a notion of cocomplete category and a cocomplete category having images has also unions, by \cite[p.48]{MR0202787}. 

\paragraph{Monoidal categories} If $(\CatC, \otimes_{\CatC}, \mathbf{I}_{\CatC})$ is a monoidal category, we will denote the \textbf{\textcolor{myblue}{associativity}}, \textbf{\textcolor{myblue}{left unit}} and \textbf{\textcolor{myblue}{right unit constraints}} 
by 
\begin{align*}     
	&\mathscr{a}_{\CatC}(X,Y,Z) \colon  (X \otimes_{\CatC} Y)  \otimes_{\CatC} Z \longrightarrow X \otimes_{\CatC} (Y  \otimes_{\CatC} Z), 
	\\
	&\mathscr{l}_{\CatC}(X) \colon \mathbf{I}_{\CatC} \otimes_{\CatC} X \longrightarrow X \text{ and }\mathscr{r}_{\CatC}(X) \colon X \otimes_{\CatC} \mathbf{I}_{\CatC} \longrightarrow X,     
\end{align*}
respectively, for objects $X$, $Y$ and $Z$ of $\CatC$. 
We recall that $\mathscr{l}_{\CatC}(\mathbf{I}_{\CatC}) = \mathscr{r}_{\CatC}(\mathbf{I}_{\CatC})$ (see \cite[Lemma XI.2.3]{MR1321145}). 
We will sometimes omit the arguments in the previous natural transformations if they are clear from the context. 
Moreover, in some expressions, especially to alleviate the notation in the composition of several morphisms of algebraic objects such as (co)algebras and (co)modules, we will sometimes omit the associativity constraint, if it is clear from the context. 
We shall typically denote the monoidal category simply by its underlying category $\CatC$, using the previous notation to denote the rest of its structure, unless otherwise stated. 

\paragraph{Symmetric monoidal category} Analogously, a symmetric monoidal category $(\CatC, \otimes_{\CatC}, \mathbf{I}_{\CatC}, \tau_{\CatC})$ will simply be denoted by $\CatC$. Here $\tau = \tau_{\CatC}$ is the braiding in the symmetric monoidal category and we write for two objects shorter $\tau_{X,Y} \colon X\otimes_\CatC Y \to Y\otimes_\CatC  X$ for the isomorphism. 

\paragraph{Monoidal functors} We remark that the notion of \textbf{\textcolor{myblue}{monoidal}} (or \textbf{\textcolor{myblue}{tensor}}) \textbf{\textcolor{myblue}{functor}} in \cite[Def. XI.4.1]{MR1321145}, is nowadays called \textbf{\textcolor{myblue}{strong}} monoidal, specially due to the pervasiveness of \textbf{\textcolor{myblue}{lax}} and \textbf{\textcolor{myblue}{oplax}} monoidal functors (see \cite[Section 3.1.1]{MR2724388}). 
We will denote the \textbf{\textcolor{myblue}{structure morphisms}} of a  lax (resp. an oplax) monoidal functor $F \colon \CatC \to \CatD$ between monoidal categories by $\varphi^{F}(X,Y) \colon F(X) \otimes_{\CatD} F(Y) \to F(X \otimes_{\CatC} Y)$ and $\upsilon^{F} \colon  \mathbf{I}_{\CatD} \to F(\mathbf{I}_{\CatC})$ (resp., $\varphi^{F}(X,Y) \colon F(X \otimes_{\CatC} Y) \to F(X) \otimes_{\CatD} F(Y)$ and $\upsilon^{F} \colon F(\mathbf{I}_{\CatC}) \to \mathbf{I}_{\CatD}$). 
Since a strong monoidal functor $F$ is just a lax monoidal functor such that the constraints $\upsilon^{F}$ and  $\varphi^{F}(X,Y)$ are isomorphisms for all objects $X, Y$, we will use the convention of the structure morphisms of the lax monoidal case also for strong monoidal functors.

We recall that  given two categories  $\CatC$ and $\CatD$, a pair of functors
$F\colon \CatC  {\longrightarrow} \CatD$,  
$G\colon \CatD  {\longrightarrow} \CatC$ 
between them, forms a pair of adjoint functors with $F$ left adjoint and $G$ right adjoint, 
if there exists a natural isomorphism between the hom-functors of the following form:
\begin{equation}
\label{eq:adj}
t(X, Y)\colon  \Hom_{\CatD}\big(F(X), Y\big) \overset{\cong}{\longrightarrow} \Hom_{\CatC}\big(X, G(Y)\big), \quad X\in {\CatC}, Y\in {\mathcal D}.
\end{equation} 
Recall that, given $X$ in $\CatC$,  
$\eta(X) =  t(X,F(X))(\id_{F(X)}) \colon X \to G(F(X))$ 
is called the \textbf{\textcolor{myblue}{unit}} of the adjunction, and, given $Y$ in $\CatD$, 
$\epsilon(Y) = t(G(Y),Y)^{-1}(\id_{G(Y)}) \colon F(G(Y)) \to Y$ 
is called the \textbf{\textcolor{myblue}{counit}} of the adjunction. 
Then, $t(X,Y)(g) = G(g) \circ \eta(X)$ 
and $t(X,Y)^{-1}(f) = \epsilon(Y) \circ F(f)$ for all morphisms $f \colon X \to G(Y)$ and $g \colon F(X) \to Y$.
Furthermore, the adjunction \eqref{eq:adj} is said to be \textbf{\textcolor{myblue}{monoidal}} if $F$ is strong monoidal, $G$ is lax monoidal, and the natural transformations $\eta \colon \id_{\CatC} \to G \circ F$ and $\epsilon \colon F \circ G \to \id_{\CatD}$ are monoidal transformations, \textit{i.e.} the diagrams
\[
\begin{tikzcd}[column sep = 2cm]
X \otimes_{\CatC} X'
\arrow[d, "\id_{X \otimes_{\CatC} X'}"]
\arrow[r, "\eta(X) \otimes_{\CatC} \eta(X')"]
&
G(F(X)) \otimes_{\CatC} G(F(X')) 
\arrow[d, "{G(\varphi^{F}(X,X')) \circ \varphi^{G}(F(X),F(X'))}"]
\\
X \otimes_{\CatC} X'
\arrow[r, "\eta(X \otimes_{\CatC} X')"]
&
G(F(X \otimes_{\CatC} X')) 
\end{tikzcd}
\]
and 
\[
\begin{tikzcd}[column sep = 2cm]
F(G(Y)) \otimes_{\CatD} F(G(Y')) 
\arrow[r, "\epsilon(Y) \otimes_{\CatD} \epsilon(Y')"]
\arrow[d, "{F(\varphi^{G}(Y,Y')) \circ \varphi^{F}(G(Y),G(Y'))}"']
&
Y \otimes_{\CatD} Y'
\arrow[d, "\id_{Y \otimes_{\CatD} Y'}"]
\\
F(G(Y \otimes_{\CatD} Y')) 
\arrow[r, "\epsilon(Y \otimes_{\CatD} Y')"]
&
Y \otimes_{\CatD} Y'
\end{tikzcd}
\]
are commutative for all $X, X'$ in $\CatC$ and $Y, Y'$ in $\CatD$.

\section{Categorical locality}
\label{sect:cat-locality}
To categorically phrase what we mean by a locality we fix a symmetric monoidal category $\CatC$. 
\begin{definition}\label{defn:cat_locality}
Given an object $X$ in $\CatC$, a \textbf{\textcolor{myblue}{categorical
locality}} on $X$ is a subobject $i_X\in\operatorname{Sub}(X\otimes X)$ such that
$\tau_{X,X}$ restricts to $i_X$.
Calling \(T_X\) the source of \(i_X\), there exists a morphism $\tau_{X,X}|_{T_{X}}^{T_{X}} \colon T_{X} \to T_{X}$ such that $\tau_{X,X} \circ i_{X} = i_{X} \circ \tau_{X,X}|_{T_{X}}^{T_{X}}$. 
\end{definition}

The above definition identifies the possible localities as objects in the slice category of a tensor product. The corresponding morphisms are however not morphisms in the slice category as the next definition will show.

\begin{definition}\label{def:loccat}
Let $\CatC$ be a symmetric monoidal category.  
Define the category $\Loc(\CatC)$ whose objects are all triples $\mathbf{X}=(X,T_{X},i_{X})$ with $X$ an object of $\CatC$ and $(T_{X},i_{X})$ a categorical locality on $X$, and whose space of morphisms from $\mathbf{X}$ to $\mathbf{Y}$ is formed by the set of all morphisms $f \colon X \to Y$ in $\CatC$ such that $(f \otimes_{\CatC} f)$ restricts to $T_{X}$ and $T_{Y}$, \textit{i.e.} there exists a morphism $f^{\otimes_{\CatC} 2}|_{T_{X}}^{T_{Y}} \colon T_{X} \to T_{Y}$ (necessarily unique) in $\CatC$ such that the diagram
\begin{equation}\label{diag_defn_loc_mor}
\begin{tikzcd} 
	  T_{X} 
	  \arrow[r, "i_{X}"]
	  \arrow[d, "f^{\otimes_{\CatC} 2}|_{T_{X}}^{T_{Y}}", swap]
	  &
	  X \otimes_{\CatC} X
	  \arrow[d, "f^{\otimes_{\CatC} 2}"]
	  \\
	  T_{Y} 
	  \arrow[r, "i_{Y}"]
	  &
	  Y \otimes_{\CatC} Y
\end{tikzcd}
\end{equation}
commutes. 
The composition of morphisms of $\Loc(\CatC)$ is induced by the composition of $\CatC$. 
\end{definition}
We remark that for a given object \(X\) in \(\CatC\) there are multiple possible localities.
We will often use the notation \(\mathbf{X}\coloneqq(X,T_X,i_X)\) to distinguish between \(X\) and \(X\) with a given choice of locality structure.
Evidently \(\CatC\) is a subcategory of \(\Loc(\CatC)\) where \(X\) is identified with \((X,X\otimes_\CatC X,\id_{X\otimes_\CatC X})\).
\begin{remark}
\label{remark:res-iso}
It is easy to see that, in \zcref{defn:cat_locality}, $\tau_{X,X}|_{T_{X}}^{T_{X}}\colon  T_{X} \to T_{X}$ is an automorphism in $\CatC$, its inverse is given by itself, so $\tau_{X,X}$ is an isomorphism of localities between $T_{X}$ and itself. 
\end{remark}
\begin{example} 
\label{example:set}
Let $\CatC = \Set$ be the symmetric monoidal category of sets endowed with the tensor product given by the Cartesian product and the braiding given by the usual flip. 
In this case, a categorical locality on a set $X$ can (and will) be simply denoted by a subset $T_X\subseteq X \times X$, so we will omit to mention the inclusion map $i_{X}$. 
Then $\Loc(\CatC)$ is (equivalent to) the category of locality sets, introduced in \cite[Definition 2.1.]{CGPZ}.
We will for this reason simply refer to a categorical locality on a set in $\CatC = \Set$ as a \textbf{\textcolor{myblue}{(set-based) locality}}.
\end{example}

Before we continue let us comment on the relation of categorical localities in $\Set$ with other constructions from category theory.
\begin{remark}
For the category $\Set$ a locality is a certain type of symmetric relation for a set $X$. Every locality can be viewed as a symmetric object in the category $\mathbf{Rel}$ of relations. Therefore localities are closely related to internal relations in the sense of \cite{relcat84}. Note however, that localities are always given as relations of $X$ on itself, i.e. with respect to the product $X\times X$. Hence, the subcategory of $\mathbf{Rel}$ formed by localities is rather small (consisting only of symmetric relations on $X\times X$). 

Similarly, the categorical localities for other categories $\CatC$ (such as $\Vect$) we are about to discuss, can be viewed as elements in $\mathbf{Rel}(\CatC)$, i.e. as certain internal relations in the category $\CatC$.
\end{remark}
\begin{example} 
\label{example:vectorspace}
Let $\CatC = {}_\kk\Vect$ be the symmetric monoidal category of $(\kk-)$vector spaces endowed with the (algebraic) tensor product and the braiding given by the usual flip  $\tau(V,V)\colon V\otimes V\to V\otimes V$. 
A categorical locality on a vector space $V$ is a pair $(T_V, i_V)$ with $i_V\colon T_V\to V\otimes V$ a monomorphism such that $\tau(V,V)$ restricts to $T_V$. So $T_V$ is a linear  subspace of $V\otimes V$, in particular, it contains the $0$ element and  
\begin{equation}\label{eq:linTV}\left(x\otimes y_1 \in T_V\, \wedge\, x\otimes y_2 \in T_V\right)\Longrightarrow x\otimes ( \lambda_1 y_1+\lambda_2 y_2)\in T_V\quad \forall \lambda_1, \lambda_2\in \kk.\end{equation}
 So it induces a locality vector space in the sense of  \cite[Paragraph 1.1]{CGPZ} (cf.\, the discussion in Section \ref{sect:locvect_comparisom}).
 Note that Eqn. \eqref{eq:linTV} implies that
 \[\left(x_i\otimes y_j \in T_V\, \forall i, j\in \{1, 2\}\right)\Longrightarrow (\lambda_1 x_1+\lambda_2 x_2)\otimes ( \mu_1 y_1+\mu_2 y_2)\in T_V\quad \forall \lambda_i, \mu_j\in \kk.\]
For simple concrete examples of localities in $\Vect$, take a vector space $V$. Pick some splitting $V=V_1\oplus V_2$ as an internal direct sum of subspaces of $V$. Then
$T_V\coloneqq  (V_1\otimes V_2)\oplus (V_2\otimes V_1)$ together with the canonical injection in $V\otimes V$ gives a categorical locality.
\end{example}
\begin{example} 
\label{example:poset}
Let $P$ be a bounded below meet-semilattice, \textit{i.e.} $P$ is a poset (partially ordered set) with partial order $\leqslant$ with a minimum $0_{P}$ such that, given $a,b \in P$, the infimum $a \wedge b$ of $a$ and $b$ exists in $P$.
We assume further that there is a map $\iota : P \to P$ satisfying that $a \wedge \iota(b) = 0_{P}$ if and only if $\iota(a) \wedge b = 0_{P}$.
Define 
\[     \tau_{P,\iota} = \big\{ (a,b) : a \wedge \iota(b) = 0_{P} \big\}  \subseteq P \times P.     \]
Then, it is easy to see that $\tau_{P,\iota}$ is a locality on $P$, that we will call the \textbf{locality associated with the partial order and the map $\iota$}. 
As concrete examples of the previous construction we can mention the following ones. 
\begin{enumerate}[label=(POS.\arabic*)]
    \item Given a set $X$, we consider the poset $\mathscr{P}(X)$ of all subsets of $X$ endowed with the order given by (ascending) inclusion $\subseteq$ and the map $\iota$ given by the identity.
    \item Given a vector space $V$, we consider the poset $\mathcal{S}(V)$ of all vector subspaces of $V$ endowed with the order given by (ascending) inclusion $\subseteq$ and the map $\iota$ given by the identity.
    \item\label{item:vb} Given a vector bundle $E$ over a manifold $M$, we consider the poset $\mathscr{P}(E)$ of all subsets of $E$ endowed with the order given by (ascending) inclusion $\subseteq$ and the map $\iota$ given by sending a subset $A \subseteq E$ to $\operatorname{inv}(A)$, where $\operatorname{inv} : E \to E$ is the morphism of vector bundles sending $(p,v)$ to $(p,-v)$ for $p \in M$ and $v \in E_{p}$.
\end{enumerate}
\end{example}
\subsection{Symmetric monoidal structure on the category of categorical localities}\label{sect:symm_mon}
An immediate advantage of the categorical language is that the monoidal
structure of the underlying category induces a monoidal structure on
the locality category in a natural way. The proof of \zcref{thmA} thus becomes almost a triviality (cf. the construction of the locality tensor product in \cite{CFLP25})

\begin{theorem}\label{prop:tensor}
Let $(\CatC, \otimes_{\CatC}, I_{\CatC}, a^{\CatC}, l^{\CatC}, r^{\CatC}, \tau^{\CatC})$ be a symmetric monoidal category such that the tensor product of any two monomorphisms is a monomorphism. Then $\Loc(\CatC)$ carries a canonical symmetric monoidal structure. More precisely, for objects $\mathbf{X}=(X,T_X,i_X)$, and $\mathbf{Y}=(Y,T_Y,i_Y)$ of $\Loc(\CatC)$, define the tensor product $\mathbf{X}\otimes\mathbf{Y} := \bigl( X\otimes_{\CatC}Y,\, T_X\otimes_{\CatC}T_Y,\, i_{X\otimes Y} \bigr)$, where 
\[ i_{X\otimes Y} := \chi_{X,Y}\circ (i_X\otimes_{\CatC}i_Y) \colon T_X\otimes_{\CatC}T_Y \longrightarrow (X\otimes_{\CatC}Y) \otimes_{\CatC} (X\otimes_{\CatC}Y), \] 
and 
$\chi_{X,Y}\colon (X\otimes_{\CatC}X) \otimes_{\CatC} (Y\otimes_{\CatC}Y) \xrightarrow{\ \cong\ } (X\otimes_{\CatC}Y) \otimes_{\CatC} (X\otimes_{\CatC}Y)$ 
is the canonical interchange isomorphism obtained by exchanging the two middle tensor factors. For morphisms $f\colon\mathbf{X}\rightarrow\mathbf{X}', g\colon\mathbf{Y}\rightarrow\mathbf{Y}'$ in $\Loc(\CatC)$, define $f\otimes g := f\otimes_{\CatC}g$. The tensor unit is $\mathbf{I}_{\Loc} := \bigl( I_{\CatC}, I_{\CatC}, (l^{\CatC}_{I_{\CatC}})^{-1} \bigr)$.
The associator, the left and right unit constraints, and the symmetry of $\Loc(\CatC)$ are induced by the corresponding constraints of $\CatC$. In particular, for all $\mathbf{X},\mathbf Y\in\Loc(\CatC)$, the braiding $ \tau^{\CatC}_{X,Y}\colon \mathbf{X}\otimes_{\Loc}\mathbf Y \longrightarrow \mathbf Y\otimes_{\Loc}\mathbf{X}$ is an isomorphism in $\Loc(\CatC)$. \end{theorem} 

\begin{proof} 
We use the coherence theorem for symmetric monoidal categories throughout the proof. Thus, whenever no ambiguity can arise, we omit associativity and unit constraints from calculations involving iterated tensor products. Every equality written in this notation represents the corresponding canonical coherence diagram in $\CatC$. We divide the proof into several steps.  
\paragraph{Step 1: The tensor product of two categorical localities is a categorical locality.} As the tensor product preserves monomorphisms, also $i_x\otimes_\CatC i_Y$ is a monomorphism. Since $\chi_{X,Y}$ is an isomorphism, $i_{X\otimes Y} = \chi_{X,Y}\circ(i_X\otimes_{\CatC}i_Y)$ is also a monomorphism. It remains to prove that the symmetry $\tau^{\CatC}_{X\otimes Y,X\otimes Y} \colon (X\otimes_{\CatC}Y) \otimes_{\CatC} (X\otimes_{\CatC}Y) \to (X\otimes_{\CatC}Y) \otimes_{\CatC} (X\otimes_{\CatC}Y)$ restricts to $T_X\otimes_{\CatC}T_Y$. Since $\mathbf{X}$ and $\mathbf{Y}$ are categorical localities, the symmetry $\tau_{X,X}^\CatC$ and $\tau_{Y,Y}^\CatC$ restrict and a direct calculation exploiting the coherence axioms for the symmetric braiding imply that $\tau^{\CatC}_{X\otimes Y,X\otimes Y}$ restricts to $T_X\otimes_{\CatC}T_Y$. It follows that $\mathbf{X}\otimes\mathbf Y$ is an object of $\Loc(\CatC)$. 

\paragraph{Step 2: The tensor product is well defined on morphisms.} Let $f\colon\mathbf{X}\rightarrow\mathbf{X}',g\colon\mathbf Y\rightarrow\mathbf Y'$ be morphisms in $\Loc(\CatC)$. By definition they factor through the subobjects and naturality of the interchange isomorphism gives 
\begin{align*} \bigl( (f\otimes_{\CatC}g) \otimes_{\CatC} (f\otimes_{\CatC}g) \bigr) \circ i_{X\otimes Y} = i_{X'\otimes Y'}\circ ( f^{\otimes 2}|_{T_X}^{T_{X'}}\otimes_{\CatC}\widehat g^{\otimes 2}|_{T_X}^{T_{X'}}). \end{align*} Hence $f\otimes_{\CatC}g$ is a morphism in $\Loc(\CatC)$. Functoriality follows from functoriality of the tensor product in $\CatC$.

\paragraph{Step 3: The tensor unit is a categorical locality.} Since $l^{\CatC}_{I_{\CatC}}$ is an isomorphism, its inverse is a monomorphism. Moreover, coherence for the symmetric monoidal structure gives $ \tau^{\CatC}_{I_{\CatC},I_{\CatC}} \circ (l^{\CatC}_{I_{\CatC}})^{-1} = (l^{\CatC}_{I_{\CatC}})^{-1}$. Thus the symmetry of $I_{\CatC}\otimes_{\CatC}I_{\CatC}$ restricts to the identity of $I_{\CatC}$. Hence $\mathbf I_{\Loc}$ is an object of $\Loc(\CatC)$.
\paragraph{Step 4: The associator, unit constraints and symmetry are locality morphisms.}\mbox{}\\
Let $\mathbf{X}=(X,T_X,i_X), \mathbf Y=(Y,T_Y,i_Y), \mathbf Z=(Z,T_Z,i_Z)$ be objects of $\Loc(\CatC)$. Then the associator 
\[ a^{\CatC}_{X,Y,Z}\colon (X\otimes_{\CatC}Y)\otimes_{\CatC}Z \to X\otimes_{\CatC}(Y\otimes_{\CatC}Z). \] 
restricts to the locality subobjects by naturality and coherence of $a$ and yields an isomorphism.

Consider the left unit constraint $l^{\CatC}_X\colon I_{\CatC}\otimes_{\CatC}X \longrightarrow X$. The locality subobject of $\mathbf I_{\Loc}\otimes_{\Loc}\mathbf{X}$ has underlying object $I_{\CatC}\otimes_{\CatC}T_X$. Naturality and coherence of the unit constraints show that it restrict to the locality subobject. Its inverse is also a locality morphism, with restriction $(l^{\CatC}_{T_X})^{-1}$. Similarly, the right unit constraint is a locality morphism whose inverse is also a locality morphism. Hence the unit constraints of $\CatC$ induce natural isomorphisms in $\Loc(\CatC)$. 

Consider the symmetry $\tau^{\CatC}_{X,Y}\colon X\otimes_{\CatC}Y \longrightarrow Y\otimes_{\CatC}X$. Naturality of the symmetry and coherence of symmetry braidings gives 
\begin{align*} \bigl( \tau^{\CatC}_{X,Y} \otimes_{\CatC} \tau^{\CatC}_{X,Y} \bigr) \circ i_{X\otimes Y} = i_{Y\otimes X} \circ\tau^{\CatC}_{T_X,T_Y}. 
\end{align*} 
Therefore $\tau^{\CatC}_{X,Y}$ is a locality morphism. Its inverse $\tau^{\CatC}_{Y,X}$ is also a locality morphism and the symmetry of $\CatC$ induces a symmetry on $\Loc(\CatC)$.

Finally, consider the forgetful functor $
U\colon \Loc(\CatC) \to \CatC,  (X,T_X,i_X)\longmapsto X$. This functor is faithful. The associator, unit constraints, and symmetry constructed above have as their underlying morphisms the corresponding coherence morphisms in $\CatC$. Consequently, the pentagon, triangle, and symmetry diagrams commute in $\Loc(\CatC)$ because their images under the faithful functor $U$ are the corresponding commuting diagrams in $\CatC$. It follows that \[ \bigl( \Loc(\CatC), \otimes_{\Loc}, \mathbf I_{\Loc}, a^{\Loc}, l^{\Loc}, r^{\Loc}, \tau^{\Loc} \bigr) \] is a symmetric monoidal category. \end{proof}

\begin{remark} Let $(X_1, T_1),\ldots, (X_n, T_n)$ be objects in $\Loc(\CatC)$, then $T_{X_1\otimes_\CatC\ldots\otimes_\CatC X_n}$  can be defined inductively on the degree $n$.  
\end{remark}

Here is a first example   illustrating \zcref{prop:tensor}.

\begin{example}\label{ex:locaVS_new}
The category $_\kk \Vect$ is a symmetric monoidal category with respect to the algebraic tensor product. As the tensor product is exact \cite[Proposition 4.2.1]{EaGaNaO15} and vector spaces are free modules (hence flat), the tensor product preserves monomorphisms, whence $_\kk\Vect$ satisfies the assumptions of \zcref{prop:tensor}.

We thus obtain the category $\Loc(_\kk \Vect)$ of locality vector spaces, which is a symmetric monoidal category with respect to the locality tensor product.
\end{example}
Note that  the category $\Loc(_\kk\Vect)$ introduced in Example \ref{ex:locaVS_new}  differs from the category of locality vector spaces introduced in \cite{CGPZ}. We will discuss the difference in Section \ref{sect:locvect_comparisom} below.

\subsection{Localities, slice categories and the Grothendieck construction}
\label{Sec:gpull-back_v2CAT}

We will now consider two categorical structures related to localities via the
Grothendieck construction  \cite[Section B.1.3]{John02}, which we now recall.

Given a category \(\CatC\) and a functor \(F\colon\CatC\to\mathbf{CAT}\) (where the target is the $2$-category of not-necessarily small categories), the
Grothendieck construction \(\int_\CatC F\) is a category whose objects are pairs
\((X, x)\) with \(X\) an object of \(\CatC\) and \(x\) an object of \(F(X)\).
Morphisms \((X,x)\to (Y,y)\) are pairs \((f, \phi)\) with \(f\colon X\to Y\) in
\(\CatC\) and \(\phi\colon F(f)(x)\to y\) in \(F(Y)\).

We now apply this to the functor \(F\colon \CatC\to\Cat\) with
\(F(X)=\CatC/(X\otimes X)\), \(F(f)=(f\otimes f)_!\).
The Grothendieck construction \(\int_\CatC F\) has objects $(X, A
\to X \otimes X)$ for $X \in \CatC$ and its morphisms are
pairs $(f\colon X \to Y, g \colon A \to B)$ of morphisms in $\CatC$ such that
\begin{equation}\label{eq:commL}
\begin{tikzcd}
  A\rar{}\ar[d, "g"']&X\otimes_\CatC X\dar{f\otimes_\CatC f}\\
  B\rar{}&Y\otimes_\CatC Y
\end{tikzcd}
\end{equation}
commutes.
The category $\int_\CatC F$ always carries the structure of an opfibration
$\int_\CatC F \to \CatC$, over $\CatC$.

We can now restrict the category $\int_\CatC F$ to the full subcategory
$\mathbf{L}$ of all objects $(X,A \hookrightarrow X \otimes X)$ such that
\(\tau_{X,X}\) restricts to $A \to X \otimes X$.

\begin{lemma}
The category $\mathbf{L}$ is equivalent to $\Loc (\CatC)$.
\end{lemma}
\begin{proof}
We define a functor $\mathbf{I} \colon \mathbf{L} \to \Loc (\CatC)$ via
$\mathbf{I}(X,A\to X \otimes X) := (X,A,A \to X \otimes X)$ and $\mathbf{I}(f\colon X
\to Y, g \colon A \to B):= f$. By construction $\mathbf{L}$ contains only
objects with symmetric image such that the map $A \to X \otimes X$ is a
monomorphism, in other words, the object is a locality and thus in
$\Loc(\CatC)$. Further, by commutativity of \eqref{eq:commL}, a morphism in the
image of $\mathbf{L}$ factors through the locality subobject, whence the functor
makes sense. The functor is fully faithful as for a morphism the required
factorisation exists by definition and uniqueness comes from the inclusion being
a monomorphism. Finally, $\mathbf{I}$ is essentially surjective as every object
in $\Loc(\CatC)$ is represented by a monomorphims into the tensor square, whence
it is an object of $\mathbf{L}$. We thus obtain an equivalence of categories.
\end{proof}
So the locality category could be obtained as a full subcategory of a certain
Grothendieck construction. This yields an alternative route to obtain the
locality tensor product as one could infer it from a monoidal structure on the
fibration $\int_\CatC F$ which the fibration inherits from $\CatC$ (see e.g. \cite{MaV20}, this
essentially means one would need to prove that $F$ is a monoidal
functor). Since the monoidal structure was established differently in
\zcref{sect:symm_mon} we refrain from discussing the necessary details for this
approach.

While it is interesting that the Grothendieck construction gives a
different perspective on locality categories, this view is limited as we
shall see now. The second objective of this section is to give one of the most
general ways of constructing categorical localities we are aware of. 
\begin{definition}
\label{definition:gen-pull-back}
Let $\CatC$ be a symmetric monoidal category with pull-backs. 
Let $X$ and $Y$ be two objects in $\CatC$ and let $g : X^{\otimes_{\CatC} 2} \to Y$ be a morphism. 
Given a fixed subobject $i' : Y' \to Y$, consider the pull-back diagram 
\begin{equation}\label{diag:pb}
\begin{tikzcd} 
	  T_{X} 
	  \arrow[r, "i_{X}", dashed]
	  \arrow[d,dashed]
	  &
	  X^{\otimes_{\CatC} 2}
	  \arrow[d, "g"]
	  \\
	  Y'
	  \arrow[r, "i'"]
	  &
	  Y
\end{tikzcd}
\end{equation}
If $\tau_{X,X}$ restricts to  $T_{X}$ and itself, then $(X, T_{X}, i_{X})$ is a
categorical locality on $X$, that we call the
\textbf{\textcolor{myblue}{generalized pull-back categorical locality associated
with $g \colon X^{\otimes_{\CatC} 2} \to Y$ and the subobject $i' \colon Y' \to
Y$}}. 
\end{definition} 

So loosely speaking, $T_X$ is the inverse image of $Y'$ along $g$, i.e. the
subobject of pairs in $X\otimes X$ whose image under $g$ factors through  $i'
\colon Y' \to Y$.
The following result gives a sufficient condition on a morphism $g \colon
X^{\otimes_{\CatC} 2} \to Y$ and a subobject $i' : Y' \to Y$ so that
$\tau_{X,X}$ restricts to an isomorphism between $T_{X}$ and itself for the
morphism $i_{X}$ described in the previous definition. 

\begin{lemma}
\label{lemma:gpb} Let $\CatC$ be a symmetric monoidal category with pull-backs.
Let $X, Y \in \text{Ob} \CatC$, $g \colon  X^{\otimes_{\CatC} 2} \to Y$ be a
morphism and let $i' \colon Y' \to Y$ be a subobject of $Y$. Assume that there
is an isomorphism $t \colon Y \to Y$ restricting to an isomorphism between $Y'$
and itself (\textit{i.e.} there is an isomorphism $t' \colon Y' \to Y'$ such
that $i' \circ t' = t \circ i'$) satisfying that $g \circ \tau_{X,X} = t \circ
g$. Then $\tau_{X,X}$ restricts to an isomorphism between $T_{X}$ and itself for
the morphism $i_{X}$ described in \zcref{definition:gen-pull-back} and, in
particular, $(X, T_{X}, i_{X})$ is a categorical locality on $X$.
\end{lemma}
\begin{proof}
Let us denote by $g' \colon T_{X} \to Y'$ the left vertical morphism of the
diagram in \zcref{definition:gen-pull-back}, so the commutativity of that
diagram is tantamount to $g  \circ i_{X} = i'  \circ g'$. Consider then the
morphisms $h = \tau_{X,X} \circ i_{X} \colon T_{X} \to X^{\otimes_{\CatC} 2}$
and $k = t' \circ g' \colon T_{X} \to Y'$. Since \[     g \circ h = g \circ
\tau_{X,X} \circ i_{X} = t \circ g  \circ i_{X} = t \circ i'  \circ g' = i'
\circ t' \circ g' = i' \circ k, \] the pull-back square in
\zcref{definition:gen-pull-back} tells us that there exists a morphism $\tau' :
T_{X} \to T_{X}$ such that $h = i_{X} \circ \tau'$ and $k = g' \circ \tau'$, so
\textit{a fortiori} we have that $\tau_{X,X} \circ i_{X} = h = i_{X} \circ
\tau'$, and thus $\tau'$ is the (necessarily unique) restriction morphism
$\tau_{X,X}|_{T_{X}}^{T_{X}} : T_{X} \to T_{X}$ of $\tau_{X,X}$ to $T_{X}$ and
itself. By \zcref{remark:res-iso}, $\tau_{X,X}|_{T_{X}}^{T_{X}} $ is an
isomorphism, and the result follows. 
\end{proof}

\begin{definition}
\label{defn:pull-back} Given a categorical locality $(Y,T_{Y},i_{Y})$ on the
object $Y$ of $\CatC$ as well as a morphism $f \colon X \to Y$ in $\CatC$, we
define the \textbf{\textcolor{myblue}{pull-back categorical locality}}
$(X,T_{X},i_{X})$ on $X$ as the generalized pull-back categorical locality
associated with the morphism $f \otimes_{\CatC} f$ and the subobject $i_{Y} :
T_{Y} \to Y \otimes_{\CatC} Y$. It is direct that the conditions of
\zcref{lemma:gpb} are verified for $t = \tau(Y,Y)$.
\end{definition}
Pull-back categorical localities are localities, so we may view the upper row of
the diagram \eqref{diag:pb} as an element in the fibered category given by the
Grothendieck construction. However the pull-back diagram \eqref{diag:pb} is a
diagram in $\CatC$ and there is no reason why the lower row should in any way be
related to the image of the $2$-functor $\mathbb{L}$. Indeed, the examples to be
discussed in the following are not accessible from the Grothendieck construction
without passing through $\CatC$. This points towards a deeper problem when it
comes to morphisms in the locality category: Constructing localities from
objects in a linear category, such as vector spaces, one might assume that
linearity of the hom-sets survives in a suitable way. This is not the case as we
will discuss in \zcref{sect:summability}.

\subsection{Examples of categorical localities}
In this section we collect several typical examples of localities. 

\subsection*{Basic examples}
\begin{example}
\label{example:orth}
Let $V$ be a Hilbert space over the field $\Bbbk = \RR$  or $\CC$ endowed with inner product $\gamma \colon V \times V \to \Bbbk$.
Consider the generalized pull-back locality $\tau_{V}$ defined by the map $\gamma$ and the subspace $\{0\} \subseteq \Bbbk$. 
It is clear that $\tau_{V}$ verifies the conditions of \zcref{lemma:gpb} for $t : \Bbbk \to \Bbbk$ given by taking  complex conjugate, so it defines a locality on the underlying set of $V$. 
More explicitly, 
\[     \tau_{V} = \big\{ (v,w) \in V \times V : \gamma(v,w) = 0 \big\}.     \] 
\end{example}

\begin{example} 
\label{example:vect-span}  
Let $X$ be a set with a locality $\tau_{X} \subseteq X \times X$, 
and let $V = \operatorname{span}_{\Bbbk} \langle X \rangle$. 
Recall that, given $v \in V$, we can uniquely write $v = \sum_{x \in X} v_{x} x$ such that all but a finite number of $v_{x} \in \Bbbk$ vanish. 
Set $\operatorname{supp}(v) = \{ x \in X : v_{x} \neq 0 \}$, so $\operatorname{supp}(v)$ is a finite subset of $X$. 
Define the map 
\begin{equation}
\label{eq:supp2}
        \operatorname{Supp} : V \times V \to \mathscr{P}(X \times X)     
\end{equation} 
sending $(v,w) \in V \times V$ to 
$\operatorname{supp}(v) \times \operatorname{supp}(w) \subseteq X \times X$, and the subset
$\mathscr{P}(\tau_{X}) \subseteq \mathscr{P}(X \times X)$. 
It is easy to see that the conditions of \zcref{lemma:gpb} hold for the map $t \colon \mathscr{P}(X \times X) \to \mathscr{P}(X \times X)$ given by sending $A \subseteq X \times X$ to $\tau_{X,X}(A)$. 
We then define the generalized pull-back locality $\tau_{V}$ associated with the map \eqref{eq:supp2} and the subset $\mathscr{P}(\tau_{X}) \subseteq \mathscr{P}(X \times X)$. 
Explicitly, 
\[     \tau_{V} = \big\{ (v,w) \in V \times V : \operatorname{supp}(v) \times \operatorname{supp}(w) \subseteq \tau_{X} \big\}.     \]
This gives a locality on the underlying set of $V$.
\end{example}
The next two examples are analytic in nature and both involve locally convex spaces. A natural question would be if these can be understood as localities in a suitable category of locally convex spaces (with a topological tensor product giving the monoidal structure). We stress here that in both cases the locality structure is induced by a set-based locality which does not yield a natural linear subspace of the tensor square. Since categories of locally convex spaces require linearity for their morphisms, it is thus not possible to realize the localities as localities internal to such a category (due to lack of linearity). 
\begin{example}
\label{example:dist}
Let $V = \mathscr{D}'(M,E)$ denote the vector space of distributions on a (Hausdorff paracompact finite dimensional real smooth) manifold $M$ with values in a (finite dimensional smooth) vector bundle $E \to M$. We write $T^\ast M$ for the cotangent bundle of $M$ and let $\mathcal{P} (T^\ast (M\times M))$ be the set of subsets of $T^\ast (M\times M)$. Endow the distributions with the generalized pull-back locality $\tau_{V}$ associated with the map 
\[     \mathscr{D}'(M,E) \times \mathscr{D}'(M,E) \to \mathscr{P}(T^{*}M^{2}), \quad (f,g)\mapsto  \operatorname{WF}(f \boxtimes g)    \]
sending $(f,g)$ to the wavefront set of the external tensor product of distributions $\operatorname{WF}(f \boxtimes g)$, and the subset $Y' \subseteq \mathscr{P}(T^{*}M^{2})$ from the statement of \zcref{lemma:gpb} given by 
\[     Y' = \Big\{ A \subseteq T^{*}M^{2} : A \cap \big\{ (p,p,v,-v) : p \in M, v \in T^{*}_{p}M \big\} = \emptyset \Big\}.     \]
More explicitly, 
$(f,g) \in \tau_{V}$ if and only if 
\[     \operatorname{WF}(f \boxtimes g) \cap \big\{ (p,p,v,-v) : p \in M, v \in T^{*}_{p}M \big\} = \emptyset.     \] 
It is easy to see that the conditions of \zcref{lemma:gpb} are verified for $t \colon \mathscr{P}(T^{*}M^{2}) \to \mathscr{P}(T^{*}M^{2})$ sending $A$ to $\operatorname{rev}(A)$, where $\operatorname{rev} : T^{*}M^{2} \to T^{*}M^{2}$ sends $(p,q,v,w)$ to $(q,p,w,v)$ for $p,q \in M$, $v \in T^{*}_{p}M$ and $w \in T^{*}_{q}M$, so $\tau_{V}$ is a locality on the underlying set of $V$. 

Incidentally, we remark that the locality $\tau_{V}$ defined above on $V = \mathscr{D}'(M,E)$ can also be seen as an example of pull-back locality (see \zcref{defn:pull-back}). 
Indeed, consider the map 
\[     \operatorname{WF} : \mathscr{D}'(M,E) \to \mathscr{P}(T^{*}M)     \]
sending any distribution $f \in \mathscr{D}'(M,E)$ to its wavefront set $\operatorname{WF}(f)$, where $\mathscr{P}(T^{*}M)$ denotes the set of subsets of $T^{*}M$. 
Then, it is easy to see that $\tau_{V}$ is the pull-back of the locality on $\mathscr{P}(T^{*}M)$ defined in \zcref{item:vb}. 
\end{example}
\subsection{Pull-back locality on the germs of meromorphic functions with linear poles}\label{sect:mero}

\newcommand{\Hol}{\operatorname{Hol}}
\newcommand{\BHol}{\operatorname{BHol}}

\newcommand{\CHolok}{\Holo^{\C}(\C^k)}
\newcommand{\RHolok}{\Holo(\C^k)}
\newcommand{\CHoloN}{\Holo^{\C}(\C^\N)}
\newcommand{\RHoloN}{\Holo(\C^\N)}
\newcommand{\newLa}{\mathcal{L}}
\newcommand{\BnewLa}{\mathbf{\newLa}}
\newcommand{\Mer}{\operatorname{Mer}}
\newcommand{\Mero}{\mathcal{M}}
\newcommand{\CMerok}{\Mero_{\newLa}^{\C}(\C^k)}
\newcommand{\RMerok}{\Mero_{\newLa}(\C^k)}
\newcommand{\polarMerok}{\Mero_{\newLa,Q}^-(\C^k)}
\newcommand{\CMeroN}{\Mero_{\BnewLa}^{\C}(\C^\N)}
\newcommand{\RMeroN}{\Mero_{\BnewLa}(\C^\N)}
\newcommand{\polarMeroN}{\Mero_{\BnewLa,Q}^-(\C^\N)}
\renewcommand{\C}{{\mathbb C}}
\newcommand{\Frechet}{Fr\'{e}chet}
\newcommand{\Indep}{\mathrm{Indep}}
\newcommand{\Dep}{\mathrm{Dep}}
In \cite{DPS24} a Silva space of germs of meromorphic functions in several variables with linear poles was constructed and equipped with a bilinear symmetric relation built from an orthogonality relation by means of a generalised pull-back. This example has not yet been formally treated in the locality setting.

Let us recall the definition of the space of germs of meromorphic functions. Given a positive integer $k$, from a countable set $\newLa$ of linear mappings $\C^k \to \C$ which does not contain the zero-map, we build the semi-group (without unit)
  \[
     \mathcal{S}_{\newLa} \coloneq \{L_1 \cdot L_2 \cdots L_m \mid L_1, \ldots , L_m \in {\newLa} , m \in \N \}
  \]
  generated by the set $\newLa$. 
  For an element $P \colon \C^k \to \C$ of $\mathcal{S}_{\newLa}$, and $n\in \N$ we define the space
  \[
     \Mer_{P}^{\C} (B_{1/n}(\C^k)) \coloneq \left\{\frac{f}{P} \middle| f \in \BHol^{\C}(B_{1/n}(\C^k))\right\},
  \]
  where $B_{1/n}(\C^k) \coloneq \{z \in \C^k \mid \lVert z \rVert < 1/n\}$ is the (open) ball of radius $1/n$ in $\C^k$ and $\BHol^\C (U)$ is the space of complex valued bounded holomorphic functions on the set $U$.
  The topology on $\Mer_{P}^{\C} (B_{1/n}(\C^k))$ is the one turning $\Phi_{P,n}\colon \Mer_{P}^{\C} (B_{1/n}(\C^k)) \to \BHol (B_{1/n}(\C^k)), f/P \mapsto f$ into an isomorphism of Banach spaces.

  Define $P \preceq Q$ if $P=Q$ or $Q = P \cdot R$ for $P,Q,R \in \mathcal{S}_{\newLa}$. Then $\mathcal{S}_{\newLa} \times \N$ admits a partial order via $(P,n) \leq (Q,m) \Leftrightarrow P\preceq Q$ and $n \leq m$. If $(P,n)\leq(Q,m)$, there is a canonical map  $\iota_{(P,n),(Q,m)} \colon \Mer_{P}^{\C} (B_{1/n}(\C^k)) \to \Mer_{Q}^{\C} (B_{1/m}(\C^k)), f/P \mapsto (f\cdot (Q/P))|_{B_{1/m}(\C^k)} /Q.$
  yielding an inductive system $\left(\Mer_{P}^{\C}(B_{1/n}(\C^k))\right)_{P\in \mathcal S_{\newLa}, n\in \N}$ of Banach spaces. The space of meromorphic germs on $\C^k$ with linear poles in $\newLa$ is defined as the locally convex inductive limit of this system
  \[
     \CMerok \coloneq \lim_{\longrightarrow} \Mer_{P}^{\C} (B_{1/n}(\C^k)).
  \]
 Now $\CMerok$ is a complex Silva space (see \cite[Prop. 1.9]{DPS24}). Embedding $\C^k$ canonically into $\C^{k+1}$ one obtains an inductive system of the spaces $\CMerok$ which allows one to define the space of meromorphic germs with linear poles in $\newLa$ on $\C^\N$ as
  $$\CMeroN =\lim_{k \to \infty} \CMerok.$$
  Again $\CMeroN$ is a Silva space as a countable inductive limit of Silva spaces and one studies the real subspace $\RMeroN$ of all elements in $\CMeroN$ sending $\R^\N$ to real values. 

  Fix for every $k \in \N$ a complex inner product (a sesquilinear form which is linear in the first component)
  \[
     Q_k\colon \C^k\times \C^k \to \C, 
  \]
  that is compatible with the canonical inclusion $\text{inc}_k \colon \C^k\hookrightarrow \C^{k+1}, k\in \N$, i.e.
\begin{equation}\label{eq:Qiota}Q_{k+1}\circ (\text{inc}_k \times \text{inc}_k)= Q_k,\quad \text{and } e_{k+1} \perp_{Q_{k+1}} \text{Im }\text{inc}_k\quad \forall k\in \N.
  \end{equation} 
  Moreover, we shall require for every $Q_k$ that $Q_k|_{\R^k \times \R^k}$ is a real inner product.
  The map $\text{inc}_k$ induces a canonical surjection $\text{inc}_k^*\colon(\C^{k+1})^*\hookrightarrow(\C^{k})^*$ by pull-back $\text{inc}_k^* (L)(v)\coloneq L(\text{inc}_k(v))$ and for any $ L_1\in(\C^{k})^*$, $ L_2\in(\C^{k+1})^*$ we have for the coordinate projection $\text{pr}_k$
\begin{equation}\label{eq:iotapr} \left(\mathrm{pr}_k^* (L_1)\right)^* = \text{inc}_k (L_1^*), \quad \left(\text{inc}_k^* (L_2)\right)^* = \mathrm{pr}_k (L_2^*).
  \end{equation} 
  \begin{example}
  For sesquilinear inner products $Q_k$, we write $\overline{\cdot}$ for complex conjugation. Then for $k=1$, $L_1= \overline{c} e_1^*$, $L_2=\overline{a}e_1^*+ \overline{b}e_2^*\in(\C^{2})^*$, $L_1^*=\overline{a} e_1+ \overline{b}e_2$, $\mathrm{pr}_1^*(L_1)= \overline{c} e_1^*\circ \mathrm{pr}_1= \overline{c} e_1^*+0 e_2^*$, $\mathrm{pr}_1(L_2^*)=\overline{a} e_1$, $\mathrm{inc}_1 (L_1^*)= \overline{c}e_1+ 0 e_2$, $\mathrm{inc}_1^*(L_2)=\overline{a} e_1^*$ so $\left(\mathrm{pr}_1^* (L_1)\right)^* = \mathrm{inc}_1 (L_1^*)$ and $(\mathrm{inc}_1^*(L_2))^*=\mathrm{pr}_1(L_2^*)$.
  \end{example}  
  The inner product $Q$  induces an inner product on the dual space $(\C^k)^* $ defined by  
  \begin{equation}\label{duality:scal}
    Q^*_k(L_1, L_2)\coloneq \overline{Q_k(L_1^*, L_2^*)}\quad \forall L_1, L_2\in(\C^k)^*.
  \end{equation} 

  \begin{definition}[name=Definition Proposition]\label{defn:depspace}
Let $f$ be a meromorphic function defined on an open connected subset $U$ of $\C^k$ for a fixed $k\in\N$. If there are linear forms $L_1, \ldots , L_n$ on $\C^k$ and a meromorphic function $g$ on an open connected subset $W$ of $\C^n$, such that $f=g\circ\phi$ on $U\cap \phi ^{-1}(W)$, where $\phi=(L_1, \cdots, L_n)\colon \C ^k \to \C ^n$, We then say that 
\begin{itemize}
 \item $f$ \textbf{\textcolor{myblue}{depends}} on the linear subspace $\mathrm{span}(L_1, \cdots, L_n)$. 
\item  One can show that there is a smallest subspace with this property generated by some linear forms $L_1,\cdots, L_n$. We call the smallest linear subspace on which $f$ depends, $\mathrm{Dep} (f) = \mathrm{span}(L_1, \cdots, L_n) \subseteq(\C ^k)^*$, the \textbf{\textcolor{myblue}{dependence subspace}} of $f$ \cite[Definitions 2.9 and 2.13]{CGPZ}.
\end{itemize}
 \end{definition}
  The set $\mathbb{V}((\C^k)^*)$  of linear subspaces of $(\C^k)^*$ equipped with the orthogonality of vector spaces induced by $Q_k$ is a locality set. Write $U\perp^Q W$ for the locality relation. 
  We equip the space  $\CMerok$    with the  pull-back locality induced   by the map 
  \[\Dep\colon \CMerok \to {\mathbb V}((\C^k)^*)\] sending $f$ to its dependence space. These localities are compatible with the inductive system: if $f\in\CMerok$, then for the corresponding germ $f\circ \text{pr}_k$ on $\CC^{k+1}$, we have $\Dep (f\circ \text{pr}_k) \subseteq \text{pr}_k^\ast \Dep(f)$ (due to minimality of the dependence space). Moreover, $f=f\circ\text{pr}_k \circ \text{inc}_k$ implies $\Dep(f) \subseteq \text{inc}_k^\ast \Dep(f\circ \text{pr}_k)$. Combining these facts we obtain 
  \begin{equation}\label{eq:Dep_pr}
    \Dep(f\circ \mathrm{pr}_k)=\mathrm{pr}_k^*\,\Dep(f),
  \end{equation}
  and by \eqref{eq:iotapr} the map $\mathrm{pr}_k^*$ preserves $\perp^Q$.
    \begin{lemma}\label{lem:mero_ste_loc}
  For $f_1,f_2\in\CMeroN$ choose $k$ such that both are represented by germs in
  $\CMerok$ and set
  \[f_1\perp_Q f_2:\Longleftrightarrow \Dep (f_1) \perp^Q \Dep (f_2)
    \text{ in } (\C^k)^*.\]
  This does not depend on the choice of $k$, and it is a symmetric relation.
  Hence $(\CMeroN,\perp^Q)$ is a set-based locality.
  \end{lemma}
  \begin{proof}
  Passing from $k$ to $k+1$ replaces $f_i$ by $f_i\circ\mathrm{pr}_k$, hence $\Dep(f_i)$
  by $\mathrm{pr}_k^*\Dep(f_i)$ by \eqref{eq:Dep_pr}. Since
  $Q_{k+1}^*(\mathrm{pr}_k^*L_1,\mathrm{pr}_k^*L_2)=Q_k^*(L_1,L_2)$ by
  \eqref{eq:Qiota} and \eqref{eq:iotapr}, orthogonality is unchanged, so the relation
  is independent of $k$. Symmetry follows from
  $Q_k^*(L_2,L_1)=\overline{Q_k^*(L_1,L_2)}$.
  \end{proof}

\subsection{Induced functors between categories of categorical localities}\label{sect:nice_prop}

In this section we establish the following structural properties of locality
categories.
\getkeytheorem{thmB}

We prove these by showing the following statements for a finitely complete category $\CatC$:
\begin{enumerate}
  \item \textbf{Functoriality.}  
  A strong symmetric monoidal functor $F\colon \CatC \to \mathcal{D}$ preserving monomorphisms 
  induces a functor
  \[
  \mathrm{Loc}_\ell(F) : \mathrm{Loc}(\CatC) \to \mathrm{Loc}(\mathcal{D}),
  \] 
  while a lax symmetric monoidal functor $G : \mathcal{D} \to \CatC$ preserving monomorphisms 
  induces a functor
  \[
  \mathrm{Loc}_r(G) : \mathrm{Loc}(\mathcal{D}) \to \mathrm{Loc}(\CatC).
  \]   

  \item \textbf{Adjunction lifting.}  
  If $F \dashv G$ is a monoidal adjunction, then the induced functors satisfy
  \[
  \mathrm{Loc}_\ell(F) \dashv \mathrm{Loc}_r(G),
  \]
  i.e.\ the adjunction lifts from the base categories to the corresponding 
  locality categories.

  \item \textbf{Concrete realisation.}  
  In the case of the adjunction between sets and vector spaces,
  \[
  F : \mathbf{Set} \dashv {}_\kk \mathbf{Vect} : G,
  \]
  locality structures are transported explicitly via:
  \begin{itemize}
    \item pullback along the canonical bilinear map 
    $\beta_V \colon V \times V \to V \otimes_\kk V$ for $\mathrm{Loc}_r(G)$,
    \item linear span of the image for $\mathrm{Loc}_\ell(F)$. 
  \end{itemize}
\end{enumerate}

\begin{remark}
The locality construction is \textbf{not} invariant under passage to the
opposite category: monomorphisms in $\CatC^\op$ correspond to epimorphisms in
$\CatC$. Thus $\Loc(\CatC^\op)$ is naturally related to a dual theory of
symmetric quotient objects rather than to $\Loc(\CatC)^\op$. We do not pursue
this dual theory here.    
\end{remark}

\begin{definition}
Let $\CatC$ and $\CatD$ be two symmetric monoidal categories and let $F \colon \CatC \to \CatD$
be a strong symmetric monoidal functor preserving monomorphisms. Define the functor
$\Loc_{\mathcal{l}}(F) : \Loc(\CatC) \to \Loc(\CatD)$ sending the triple
$(X,T_{X},i_{X})$ to $(F(X), T_{F(X)}, i_{F(X)})$, where the categorical
locality $(T_{F(X)}, i_{F(X)})$ is given as the morphism 
\[
\begin{tikzcd}[column sep = 2cm] 
		F(T_{X}) 
		\arrow[r, "F(i_{X}) "]
		&
		F(X \otimes_{\CatC} X)
		\arrow[r, "{\varphi^{F}(X,X)^{-1}}"]
		&
		F(X) \otimes_{\CatD} F(X)
\end{tikzcd}
\]
in $\CatD$, and sending a morphism $f : (X,T_{X},i_{X}) \to (X',T_{X'},i_{X'})$
to $F(f)$. 
\end{definition}

This defines indeed a functor. First, $i_{F(X)}=\varphi^F(X,X)^{-1}\circ F(i_X)$ is a
monomorphism, since $F$ preserves monomorphisms and $\varphi^F(X,X)$ is an isomorphism.
Since \(F\) is symmetric and \(\tau_{X,X}\) restricts to \(T_X\) and \(T_X\), we have
\begin{align*}
  \tau_{F(X),F(X)}\circ \varphi^F(X,X)^{-1}\circ F(i_X) &=
  \varphi^F(X,X)^{-1}\circ F(\tau_{X,X})\circ F(i_X) \\
  &=  \varphi^F(X,X)^{-1}\circ F(i_X)\circ F\left(\tau_{X,X}|_{T_X}^{T_X}\right)\\
  &= i_{F(X)}\circ F\left( \tau_{X,X}|_{T_X}^{T_X} \right),
\end{align*}
hence \((T_{F(X)},i_{F(X)})\) is a categorical locality on \(F(X)\). Let now \(f\colon \mathbf X\to\mathbf X'\) be a morphism in \(\Loc(\CatC)\), i.e.\
\((f\otimes_\CatC f)\circ i_X = i_{X'}\circ f^{\otimes_\CatC 2}|_{T_X}^{T_{X'}}\).
By naturality of \(\varphi^F\) we obtain
\begin{align*}
  (F(f)\otimes_\CatD F(f))\circ i_{F(X)}
  &= \varphi^F(X',X')^{-1}\circ F(f\otimes_\CatC f)\circ F(i_X)\\
  &= \varphi^F(X',X')^{-1}\circ F(i_{X'})\circ F\bigl(f^{\otimes_\CatC 2}|_{T_X}^{T_{X'}}\bigr)
   = i_{F(X')}\circ F\bigl(f^{\otimes_\CatC 2}|_{T_X}^{T_{X'}}\bigr),
\end{align*}
so \(F(f)\) is a morphism \(\Loc_\ell(F)(\mathbf X)\to\Loc_\ell(F)(\mathbf X')\).
Compatibility with identities and composition is inherited from \(F\).
\begin{definition}
\label{definition:locr}
Let $\CatC$ and $\CatD$ be two symmetric monoidal categories with $\CatC$
finitely complete, and let $G\colon \CatD \to \CatC$ be a lax symmetric monoidal functor
preserving monomorphisms. Define the functor $\Loc_{\mathcal{r}}(G)\colon
\Loc(\CatD) \to \Loc(\CatC)$ sending $(Y,T_{Y},i_{Y})$ to $(G(Y), T_{G(Y)},
i_{G(Y)})$, where $(T_{G(Y)}, i_{G(Y)})$ is given by the pull-back 
\[
\begin{tikzcd} 
	T_{G(Y)} 
	\arrow[r, dashed, "i_{G(Y)}"]
	\arrow[d, "p_Y", dashed]
	&
	G(Y) \otimes_{\CatC} G(Y)
	\arrow[d, "{\varphi^{G}(Y,Y)}"]
	\\
	G(T_{Y}) 
	\arrow[r, "G(i_{Y})"]
	&
	G(Y \otimes_{\CatD} Y)
\end{tikzcd}
\]
in $\CatC$, and sending a morphism $g \colon (Y,T_{Y},i_{Y}) \to (Y',T_{Y'},i_{Y'})$ to $G(g)$. 
\end{definition}

\begin{remark}
Note that $i_{G(Y)}$ in \zcref{definition:locr} is a monomorphism, since the
pull-back of a monomorphism is a monomorphism (see \cite[Prop.
I.7.1]{MR0202787}).
\end{remark}
To see that this functor is indeed well defined, we use the universal property of
the pull-back square in \zcref{definition:locr} twice.

\emph{Objects.} Since \(G\) is symmetric lax monoidal, naturality and symmetry give
\begin{align*}
  \varphi^G(Y,Y)\circ\tau_{G(Y),G(Y)}\circ i_{G(Y)} &=
  G(\tau_{Y,Y})\circ\varphi^G(Y,Y)\circ i_{G(Y)} 
  = G(\tau_{Y,Y}\circ i_{Y})\circ p_Y \\
  &= G(i_Y)\circ G(\tau_{Y,Y}|_{T_Y}^{T_Y})\circ p_Y.
\end{align*}
By the pull-back property there is a (unique) morphism
\(\sigma\colon T_{G(Y)}\to T_{G(Y)}\) with
\(i_{G(Y)}\circ\sigma=\tau_{G(Y),G(Y)}\circ i_{G(Y)}\), i.e.\
\(\tau_{G(Y),G(Y)}\) restricts to \(T_{G(Y)}\). Hence \((T_{G(Y)},i_{G(Y)})\) is a
categorical locality on \(G(Y)\).

\emph{Morphisms.} Let \(g\colon \mathbf Y\to\mathbf Y'\) be a morphism in
\(\Loc(\CatD)\), i.e.\
\((g\otimes_\CatD g)\circ i_Y = i_{Y'}\circ g^{\otimes_\CatD 2}|_{T_Y}^{T_{Y'}}\).
By the pull-back property of the square defining \(T_{G(Y')}\), \(G(g)\) is a locality
morphism as soon as
\(\varphi^G(Y',Y')\circ(G(g)\otimes_\CatC G(g))\circ i_{G(Y)}\) factors through
\(G(i_{Y'})\). By naturality of \(\varphi^G\),
\begin{align*}
  \varphi^G(Y',Y')\circ(G(g)\otimes_\CatC G(g))\circ i_{G(Y)}
  &= G(g\otimes_\CatD g)\circ\varphi^G(Y,Y)\circ i_{G(Y)}= G(g\otimes_\CatD g)\circ G(i_Y)\circ p_Y \\
  &= G(i_{Y'})\circ G\bigl(g^{\otimes_\CatD 2}|_{T_Y}^{T_{Y'}}\bigr)\circ p_Y .
\end{align*}
Hence there is a (unique) morphism
\((G(g)\otimes_\CatC G(g))|_{T_{G(Y)}}^{T_{G(Y')}}\colon T_{G(Y)}\to T_{G(Y')}\) with
$i_{G(Y')}\circ (G(g)\otimes_\CatC G(g))|_{T_{G(Y)}}^{T_{G(Y')}}
  = (G(g)\otimes_\CatC G(g))\circ i_{G(Y)}$  and $  p_{Y'}\circ (G(g)\otimes_\CatC G(g))|_{T_{G(Y)}}^{T_{G(Y')}}
  = G\bigl(g^{\otimes_\CatD 2}|_{T_Y}^{T_{Y'}}\bigr)\circ p_Y ,
$ so \(G(g)\) is a morphism \(\Loc_r(G)(\mathbf Y)\to\Loc_r(G)(\mathbf Y')\).
We state and prove \zcref{thmB} in the following form:
\begin{theorem}[manual-num=B']\label{lemma:adjoints}
Let $\CatC$ and $\CatD$ be symmetric monoidal categories, with $\CatC$ finitely
complete. Let $F\colon \CatC\to \CatD$ and $G\colon \CatD\to \CatC$  be a
monoidal adjoint pair $F\dashv G$, where $F$ is strong symmetric monoidal, $G$
is lax symmetric monoidal, and $F$ preserves monomorphisms. Then the induced
functors \[ \Loc_{\ell}(F)\colon\Loc(\CatC)\to\Loc(\CatD) \text{ and }
\Loc_{r}(G)\colon \Loc(\CatD)\to\Loc(\CatC) \] form an adjoint pair $
\Loc_{\ell}(F) \dashv \Loc_{r}(G)$.
\end{theorem}

\begin{proof}
  Let \(\mathbf{X}\in\Loc(\CatC)\), \(\mathbf{Y}\in\Loc(\CatD)\).
  Since \(G\) is a right adjoint, it preserves monomorphisms, so \zcref{definition:locr} applies.
  Write \(p_Y\colon T_{G(Y)}\to G(T_Y)\) for the left vertical arrow in that pullback square.
  By the pullback property, a map \(g\colon X\to G(Y)\) is a locality morphism
  \(\mathbf{X}\to\Loc_r(G)(\mathbf{Y})\) if and only if
  \(\varphi^G(Y,Y)\circ(g\otimes_\CatC g)\) restricts to \(i_X\) and \(G(i_Y)\).

  Let \(f\colon F(X)\to Y\) and let \(g\coloneqq t(X,Y)f\colon X\to G(Y)\) be its transpose.
  Using naturality of \(\varphi^G\), monoidality and naturality of \(\eta\), and
  the formula for transposition, we obtain
  \begin{align*}
    \varphi^G(Y,Y)\circ(g\otimes_\CatC g)\circ i_X &=
    G(f\otimes_\CatD f)\circ\varphi^G(F(X),F(X))\circ(\eta(X)\otimes_\CatC\eta(X))\circ i_X \\
    &= G(f\otimes_\CatD f)\circ G\left(\varphi^F(X,X)^{-1}\right)\circ\eta(X\otimes_\CatC X)\circ i_X \\
    &= G(f\otimes_\CatD f)\circ G\left( \varphi^F(X,X)^{-1} \right)\circ
    GF(i_X)\circ\eta(T_X) \\
    &= G((f\otimes_\CatD f)\circ i_{F(X)})\circ\eta(T_X) \\
    &= t(T_X,Y\otimes_\CatD Y)\bigl((f\otimes_\CatD f)\circ i_{F(X)}\bigr).
  \end{align*}

  If \(f\otimes_\CatD f\) restricts to \(T_{F(X)}\) and \(T_Y\), the calculation
  and naturality of \(t\) in its second argument give
  \[
    \varphi^G(Y,Y)\circ(g\otimes_\CatC g)\circ i_X
    = G(i_Y)\circ t(T_X,T_Y)\bigl((f\otimes_\CatD f)|_{T_{F(X)}}^{T_Y}\bigr).
  \]
  By the pullback property, \(g\otimes_\CatC g\) restricts to \(T_X\) and \(T_{G(Y)}\), with
  \[
    p_Y\circ(g\otimes_\CatC g)|_{T_X}^{T_{G(Y)}}
    = t(T_X,T_Y)\bigl((f\otimes_\CatD f)|_{T_{F(X)}}^{T_Y}\bigr).
  \]
  Conversely, suppose that \(g\otimes_\CatC g\) restricts to \(T_X\) and \(T_{G(Y)}\).
  Set \(a\coloneqq t(T_X,T_Y)^{-1}\bigl(p_Y\circ(g\otimes_\CatC g)|_{T_X}^{T_{G(Y)}}\bigr)\).
  By the calculation, the pullback square, and naturality of \(t\), we have
  \[
    t(T_X,Y\otimes_\CatD Y)\bigl((f\otimes_\CatD f)\circ i_{F(X)}\bigr)
    = G(i_Y)\circ p_Y\circ(g\otimes_\CatC g)|_{T_X}^{T_{G(Y)}}
    = t(T_X,Y\otimes_\CatD Y)(i_Y\circ a).
  \]
  Since \(t(T_X,Y\otimes_\CatD Y)\) is injective, \((f\otimes_\CatD f)\circ i_{F(X)}=i_Y\circ a\).
  Thus \(a\) is the required restriction of \(f\otimes_\CatD f\).
  Therefore \(t(X,Y)\) restricts to a bijection
$\mathbf{t}(\mathbf{X},\mathbf{Y})\colon
    \Hom_{\Loc(\CatD)}\bigl(\Loc_\ell(F)(\mathbf{X}),\mathbf{Y}\bigr)
    \xrightarrow{\ \cong\ }
    \Hom_{\Loc(\CatC)}\bigl(\mathbf{X},\Loc_r(G)(\mathbf{Y})\bigr)$.
  The bijection \(\mathbf{t}\) inherits naturality from \(t\), since the lifted functors act by \(F\) and \(G\) on morphisms.
\end{proof}

\begin{example} 
\label{example:set.vect}
Let $\CatC = \Set$ be the symmetric monoidal category of sets endowed with the tensor product given by the Cartesian product and the braiding given by the usual flip, given in \zcref{example:set} and let $\CatD = {}_{\Bbbk}\Vect$ be the symmetric monoidal category of vector spaces over a field $\Bbbk$ endowed with the usual tensor product $\otimes_{\Bbbk}$ and the braiding given by the usual flip. 
As in the case of sets, a categorical locality on a vector space $V$ can (and will) be simply denoted by a vector subspace $T_{V} \subseteq V \otimes_{\Bbbk} V$, so we will omit to mention the inclusion map $i_{V}$. 

Let $G\colon {}_{\Bbbk}\Vect \to  \Set$ be the forgetful functor and let 
$F \colon \Set \to {}_{\Bbbk}\Vect$ be its left adjoint, \textit{i.e.} the functor sending a set to the free $\Bbbk$-vector space it
generates and a map of sets to its linear extension between the free vector spaces determined by the sets. 
It is easy to see that $F$ preserves monomorphisms, $F$ is strong monoidal, $G$ is lax monoidal and the adjunction is monoidal. 
Then, by \zcref{lemma:adjoints}, the functor $\Loc_{\mathcal{l}}(F) : \Loc(\CatC) \to \Loc(\CatD)$ is left adjoint to the functor
$\Loc_{\mathcal{r}}(G) : \Loc(\CatD) \to \Loc(\CatC)$. 
Explicitly, we have for both functors the following \begin{itemize}
\item $\Loc_{\mathcal{r}}(G)$ sends a pair $(V,T_{V})$ with $V$ a vector space and a vector subspace $T_{V} \subseteq V \otimes_{\Bbbk} V$ 
to the pair $(V, \tau_{V})$, where we also  write $V$ for the underlying set of the vector space $V$ and $\tau_{V} = \beta_{V}^{-1}(T_{V}) \subseteq V \times V$ is the inverse image of $T_{V}$ 
under the canonical bilinear map $\beta_{V} \colon V \times V \to V \otimes_{\Bbbk} V$. 
\item $\Loc_{\mathcal{l}}(F)$ sends a pair $(X,\tau_{X})$ with $X$ a set and $\tau_{X} \subseteq X \times X$ 
to the pair $(V, T_{V})$, where $V = \operatorname{span}_{\Bbbk} \langle X \rangle$ denotes the vector space generated by the basis $X$ and $T_{V}=\operatorname{span}_{\Bbbk} \langle\beta_V(\tau_X) \rangle \subseteq V \otimes_{\Bbbk} V$ is the vector subspace spanned 
by the image of $\tau_{X}$ under the canonical isomorphism $\operatorname{span}_{\Bbbk} \langle X \times X \rangle \to \operatorname{span}_{\Bbbk} \langle X \rangle \otimes_{\Bbbk} \operatorname{span}_{\Bbbk} \langle X \rangle$. 
\end{itemize}
\end{example}

\begin{definition}\label{def:left.adm}
  Let \((X,T_X,i_X)\) be in \(\Loc(\CatC)\) and \(i\colon Y\hookrightarrow X\) be a fixed monomorphism into \(X\).
\begin{itemize}
    \item We say that \(j\in\CatC/X\) is \textbf{\textcolor{myblue}{admissible}} relative to \(i\) if
  \(j\otimes_\CatC i\) factors through \(i_X\).
  We denote by \(\operatorname{Adm}_{i_X}(i)\) the full subcategory of  admissible
  arrows. \item \label{def:left.polar}
 
The \textbf{\textcolor{myblue}{polar}} \(i^\circ\colon Y^\circ\to X\) of \(i\) is the terminal object in \(\operatorname{Adm}_{i_X}(i)\) whenever it exists.
  \end{itemize}
\end{definition}
In other words, the polar \(i^\circ\) of \(i\) is the unique  admissible morphism
such that every other  admissible \(j\in\CatC/X\) factors through it.
We note that this immediately implies that \(i^\circ\) itself is a monomorphism.
Indeed, let \(f,g\in\CatC/Y^\circ\) and suppose that \(i^\circ\circ f = i^\circ\circ g\).
Then, \(i^\circ\circ f\) is itself admissible since
\[
  (i^\circ\circ f)\otimes_\CatC i =
  (i^\circ\otimes_\CatC i)\circ(f\otimes_\CatC\operatorname{id}_Y) =
  i_X\circ u\circ(f\otimes_\CatC\operatorname{id}_Y)
\]
where \(u\colon Y^\circ\otimes_\CatC Y\to T_X\) is the morphism factorizing \(i^\circ\otimes_\CatC i\).
Therefore, we have the following diagram:
\[
  \begin{tikzcd}
    Z\ar[dr,"i^\circ\circ f"']\ar[rr, shift left,"f"]\ar[rr, shift right,"g"']&&\ar[dl,"i^\circ"] Y^\circ\\
    &X&
  \end{tikzcd}
\]
That is, both \(f\) and \(g\) are morphisms in \(\operatorname{Adm}_{i_X}(i)\) from
\(i^\circ\circ f\) to \(i^\circ\).
Since \(i^\circ\) is final, this implies that \(f=g\), i.e., \(i^\circ\) is a
monomorphism.
      
\zcref{def:left.adm,def:left.polar} actually refers to left-admissibility (resp.
left polar). Right-admissibility (resp. right-polar) can be defined in a similar
way. Given the symmetry condition on localities left- and right-admissibility
turn out to be equivalent. We establish this in Lemma \ref{lem:leftrightpolar} below.

\begin{lemma}\label{lem:leftrightpolar}
  Let $i \colon Y \to X$ be a
  monomorphism into \(X\) in a symmetric monoidal category $\CatC$, where $X$ is
  endowed with a categorical locality $i_X\colon T_X\to X\otimes X$. Then the
  left and right polar objects of $Y$, whenever they exist, are isomorphic. In
  particular, the left polar exists if and only if the right polar exists.
\end{lemma}
\begin{proof}
  Let us denote by \({}^\circ i\) the right polar of \(i\).
  Let \(j\colon Z\to X\) be left admissible and let \(u\) be the morphism factorizing
  \(j\otimes_{\CatC} i\), i.e., such that \(j\otimes_{\CatC} i = i_X\circ u\).
 Let  $\tau^{\CatC}_{Y, Z}\colon Y\otimes_{\CatC}Z \longrightarrow Z\otimes_{\CatC}Y$  denote  the braiding. 
  The morphism \(i\otimes_\CatC j\) factors through \(i_X\) via \(\tau|_{T_X}^{T_X}\circ
  u\circ\tau^{\CatC}_{Y,Z}\).
  
  By naturality of the braiding
  \(
    i\otimes_\CatC j = \tau^{\CatC}_{X,X}\circ(j\otimes_\CatC i)\circ\tau^{\CatC}_{Y,Z}
  \)
  so that
  \begin{align*}
    i\otimes_\CatC j &= \tau_{X,X}\circ i_X\circ u\circ\tau^{\CatC}_{Y,Z} \\
    &= i_X\circ\tau|_{T_X}^{T_X}\circ u\circ\tau^{\CatC}_{Y,Z}.
  \end{align*}
  Thus, \(j\) is also right admissible. The same argument can be repeated for the opposite
  direction, i.e., showing that every right-admissible monomorphism is also left
  admissible.
  This defines an equivalence of categories between left and right admissible
  monomorphisms relative to the same \(i\in\operatorname{Mono}(\CatC/X)\), thus
  establishing the result.
\end{proof}

We now give several examples of polars and their constructions.
\begin{example} 
\label{example:set2}
Let $\Set$ be the symmetric monoidal category of sets endowed with the tensor product given by the Cartesian product and the braiding given by the usual flip, given in \zcref{example:set}. 
Given a subset $Y$ of a set $X$ endowed with a (categorical) locality $T_X$, then the polar of $Y$ coincides with the polar set $Y^{\perp}:=\{x\in X : Y \times \{x\} \subseteq T_X \subseteq X\times X \}$ defined in \cite[Definition 2.1]{CGPZ}. 
\end{example}
\begin{example} Consider the symmetric monoidal category of vector spaces $_\kk \Vect$ in \zcref{example:vectorspace}. A categorical locality on a vector space $V$ is a monomorphism $i_V\colon T_V\to V\otimes V$, i.e. $T_V$ is a linear subspace stable under the tensor flip. Let $ W \subseteq V$ be a linear subspace, then its polar is the union of all linear subspaces $U \subseteq V$ such that $U\otimes W\to V\otimes V$ factors through $T_V$. This condition is stable under linear combinations, whence
$W^\circ = \{v \in V : v\otimes w \in T_V,\ \forall w\in W\}$ is a subobject in $_\kk\Vect$, i.e. a vector subspace of $V$. 
\end{example}

\begin{example}[Polars may not always exist]\label{ex:polar}
   A simple counterexample can be constructed by considering
  the full subcategory \(\mathbf{OddFinSet}\) of the (skeletal) category \(\mathbf{FinSet}\) of
  finite sets, consisting of those with odd cardinality.
  Consider the object \(3=1\sqcup 1\sqcup 1\) and let \(a, b, c\colon 1 \to 3\) be
  the inclusions.
  Consider the locality \(i_3 \colon 3 \to 3 \times 3\) uniquely specified by
  \[
    i_3\circ a \coloneqq (a, a),\quad i_3\circ b\coloneqq (a, b),\quad i_3\circ
    c\coloneqq (b, a).
  \]

  Consider the category \(\operatorname{Adm}_{i_3}(a)\). It's objects are
  \(j\in\mathbf{OddFinSet}/3\) such that there is a morphism \(j\times a\to i_3\).
  In particular, \(a\) and \(b\) are admissible, by definition.

  Finally, suppose that the polar \(a^\circ\) exists. Since it is monic, it must be one of
  either \(a, b, c\) or \(\mathrm{id}_3\). However, \(c\) is not admissible. If \(a^\circ
  = a\) then we get a morphism \(a\to b\), that is a commutative triangle
  \[
    \begin{tikzcd}
      1\dar{}\ar[r, "a"]&3\\
      1\ar[ur, "b"']
    \end{tikzcd}
  \]
  which by finality of \(1\), implies that the vertical arrow has to be the identity
  morphism, implying \(a=b\) which is a contradiction. The same argument holds if
  \(a^\circ=b\), therefore \(a^\circ=\mathrm{id}_3\), but this is impossible since this
  last arrow is not admissible.
\end{example}

\subsection{Relative categorical localities}\label{sect:rel_cat_loc}

In light of \zcref{ex:polar}, we now assume that every polar we consider to exist.
\begin{definition}
\label{definition:f-loc}
Let $\CatC$ be a symmetric monoidal category, let $\CatD$ be a category, 
and let $G \colon \CatD \to \CatC$ be a functor. 
Define a \textbf{\textcolor{myblue}{relative categorical locality}} (or more simply, a \textbf{\textcolor{myblue}{$G$-locality}}) on an object $Y$ of $\CatD$ as a locality $(T_{G(Y)},i_{G(Y)})$ of $G(Y)$ in $\CatC$ 
such that, for every monomorphism $i\in\CatC/G(Y)$, there is a monomorphism $j\in\CatD/Y$
such that the polar \(i^\circ\) is isomorphic to \(G(j)\). 
\end{definition}

Equivalently, we may specify that \(G(j)\) lies in \(\operatorname{Adm}_{i_{G(Y)}}(i)\)
and that it is also terminal.
\begin{definition}
\label{definition:f-loc-cat}
Let $\CatC$ be a symmetric monoidal category, let $\CatD$ be a category, 
and let $G : \CatD \to \CatC$ be a functor. 
Define the category $\Loc_{G}(\CatD)$ whose objects are all triples $(Y,T_{G(Y)},i_{G(Y)})$ with $Y$ an object of $\CatD$ and $(T_{G(Y)},i_{G(Y)})$ a $G$-locality on $Y$, and whose space of morphisms from a triple $(Y,T_{G(Y)},i_{G(Y)})$ to $(Y',T_{G(Y')},i_{G(Y')})$ is formed by the set of all morphisms $g : Y \to Y'$ in $\CatD$ 
such that $G(g)$ is a morphism from $(G(Y),T_{G(Y)},i_{G(Y)})$ to $(G(Y'),T_{G(Y')},i_{G(Y')})$ in $\Loc(\CatC)$. 
The composition of morphisms of $\Loc_{G}(\CatD)$ is induced by the composition of $\CatD$. 
\end{definition}

In the following we recall the notion of locality vector spaces from \cite[Definition 3.8]{CGPZ} and interpret it in the categorical setting.
\begin{definition}
The category ${}_{\Bbbk}\mathbf{LocVect}$ of set-based locality vector spaces\footnote{we use the adjective set-based to distinguish it from the categorical locality vector spaces from \zcref{ex:locaVS_new}.} formed by all pairs $(V,\tau_{V})$ where $V$ is a $\Bbbk$-vector space and $\tau_{V} \subseteq V \times V$ is a locality on the underlying set of $V$ (see \zcref{example:set}) satisfying that the polar set $W^{\circ}$ with respect to $\tau_{V}$ is a vector subspace of $V$ for all subsets $W \subseteq V$.
\end{definition}

\begin{example} 
\label{example:locvect}
 Consider the symmetric monoidal category $\CatC = \Set$, \zcref{example:set} and $\CatD = {}_{\Bbbk}\Vect$ the category of vector spaces over a field $\Bbbk$. 
Let $G \colon {}_{\Bbbk}\Vect \to  \Set$ be the forgetful functor. 
Then, $\Loc_{G}(\CatD)$ is precisely the category ${}_{\Bbbk}\mathbf{LocVect}$. In particular, the polars are linear subspaces since they are by definition isomorphic to an object obtained from applying the forgetful functor to a monomorphism in $_\kk\Vect$. This justifies  the adjective \emph{set-based} locality vector space.
\end{example}

\begin{lemma} \label{lem:mero-loc-vect}
Let $\RMerok$ be the real vector space of meromorphic germs with linear poles and the locality relation from \zcref{lem:mero_ste_loc}. 
Then the pair $(\RMerok,\perp^Q) \in {}_\R\mathbf{LocVect}$ i.e. it is a set-based locality vector space. 
\end{lemma} 

\begin{proof} 
We already know from \zcref{lem:mero_ste_loc} that the data defines a set-based locality. It remains to show that the polar of every subset is a vector subspace. We recall some standard properties of dependence spaces, cf. \cite[Section 2.3]{GaPaZ24},
\[ \Dep(0)=\{0\}, \text{ and } \Dep(\lambda f+\mu g) \subseteq \text{span}_\CC(\Dep(f)\cup \Dep(g)),\quad \lambda ,\mu \in \CC. \] 
If $g,f$ depend on subspaces of $(\mathbb{C}^k)^\ast$ of different dimensions, the inclusion is to be understood as an inclusion in a common dual space.

The first identity is clear. To show the inclusion,  assuming that $f$ depends on a subspace $U$ and $g$ depends on a subspace $W$, then both $f$ and $g$, and hence their linear combinations, depend on $U$ and $W$ (or a smaller subspace). Minimality of the dependence space then gives the desired inclusion.

Let $S\subseteq \RMerok$ and consider its polar 
\[ S^\circ := \left\{ f: f\perp_Q s \text{ for every }s\in S \right\}. \]
Clearly $0\in S^\circ$. Let $f,g\in S^\circ$ and let $\lambda,\mu\in\mathbb R$. For every $s\in S$, we have $\Dep(f) \perp_Q \Dep(s) $ and $\Dep(g) \perp_Q \Dep(s)$. Therefore $\mathrm{span}_\R(\Dep(f)\cup\Dep(g)) \perp_Q \Dep(s)$. By the above it follows that $\Dep(\lambda f+\mu g) \perp_Q \Dep(s)$ whence $\lambda f+\mu g\in S^\circ$. We conclude that $S^\circ$ is a vector subspace, and the assertion follows.
\end{proof}

\section{Two categories of locality vector spaces}\label{sect:locvect_comparisom}
We have obtained two categories of locality vector spaces, one known construction that we discussed in \zcref{example:locvect} and the categorical construction in \zcref{ex:locaVS_new}. In this section we use a functor adjunction to mediate between the two categories.

\begin{proposition}\label{la:new_adjunction}
For a vector space $V \in {}_\kk\Vect$, let
$\beta_V\colon V\times V\to  V\otimes_\kk V, 
\beta_V (v,w)= v\otimes w$
be the canonical bilinear map. Define two functors on objects via
\begin{align*}
L_\beta\colon {}_\kk\mathbf{LocVect}&\to \Loc(_\kk\Vect)
, L_\beta(V,\tau_V) := \left(
V,\operatorname{span}_\kk\langle \beta_V(\tau_V)\rangle
\right),\\
R_\beta \colon \Loc(_\kk\Vect)&\to {}_\kk\mathbf{LocVect}, \ R_\beta(V,T_V) := \left( V,\beta_V^{-1}(T_V)\right).
\end{align*}
and on morphisms as the identity. Then \(L_\beta\) is left adjoint to \(R_\beta\).
\end{proposition}

\begin{proof}
Let us prove first that both assignments make sense on objects.

\textbf{Step 1: $L_\beta$ makes sense on objects.}
Let \((V,\tau_V)\in {}_\kk \mathbf{LocVect}\). Since \(\tau_V\) is symmetric, the subspace
$\operatorname{span}_\kk\langle \beta_V(\tau_V)\rangle
\subseteq V\otimes_\kk V
$
is stable under the tensor flip \(V\otimes V\to V\otimes V\). Hence \(L_\beta(V,\tau_V)\) is an object of \(\Loc(_\kk\Vect)\).

\textbf{Step 2: $R_\beta$ makes sense on objects.}
Conversely, let \((V,T_V)\in\Loc(_\kk\Vect)\). Since \(T_V\) is symmetric, $\beta_V^{-1}(T_V)\subseteq V\times V
$ is a symmetric relation. Moreover, if \(S\subseteq V\), then the polar
\[
S^{\circ}:=
\{v\in V:(v,s)\in \beta_V^{-1}(T_V)\text{ for all }s\in S\}
\]
is a vector subspace of \(V\). Indeed, if \(v_1,v_2\in S^\circ\) and \(\lambda,\mu\in \kk\), then for every \(s\in S\) we have 
$v_1\otimes s,\; v_2\otimes s\in T_V$. Since \(T_V\) is a vector subspace,
$
(\lambda v_1+\mu v_2)\otimes s
=
\lambda(v_1\otimes s)+\mu(v_2\otimes s)
\in T_V$.
Thus \(\lambda v_1+\mu v_2\in S^\circ\). Hence
\(R_\beta(V,T_V)\) is an object of \({}_\kk \mathbf{LocVect}\).

\textbf{Step 3: The functors make sense on morphisms.} Both functors act as the identity on the underlying linear maps. More explicitly,
if $f\colon (V,\tau_V)\longrightarrow (W,\tau_W)
$ is a morphism in \({}_\kk \mathbf{LocVect}\), then
$(v,w)\in\tau_V
\rightarrow
(f(v),f(w))\in\tau_W$. Therefore $(f\otimes f)(v\otimes w)=f(v)\otimes f(w) \in \operatorname{span}_\kk\langle \beta_W(\tau_W)\rangle
$ for every \((v,w)\in\tau_V\). By linearity, $(f\otimes f)\left(\operatorname{span}_\kk\langle \beta_V(\tau_V)\rangle \right) \subseteq \operatorname{span}_\kk\langle \beta_W(\tau_W)\rangle,$ so \(f\) is a morphism $L_\beta(V,\tau_V)\to L_\beta(W,\tau_W)$ in $\Loc(_\kk\Vect)$.

Similarly, if$f\colon (V,T_V)\to (W,T_W)$is a morphism in \(\Loc(_\kk\Vect)\), then $(f\otimes f)(T_V)\subseteq T_W$.
Hence, if \((v,w)\in \beta_V^{-1}(T_V)\), then
$f(v)\otimes f(w)
=
(f\otimes f)(v\otimes w)
\in T_W,$
so $(f(v),f(w))\in \beta_W^{-1}(T_W)$.
Thus \(f\) is a morphism $R_\beta(V,T_V)\to R_\beta(W,T_W)
$
in \({}_\kk \mathbf{LocVect}\).

\textbf{Step 4: Adjunction.} Let \((V,\tau_V)\in {}_\kk \mathbf{LocVect}\) and
\((W,T_W)\in\Loc(_\kk\Vect)\). We claim that the identity assignment on linear maps
induces a natural bijection
\[
\Hom_{\Loc(_\kk\Vect)}
\bigl(
L_\beta(V,\tau_V),(W,T_W)
\bigr)
\cong
\Hom_{{}_\kk \mathbf{LocVect}}
\bigl(
(V,\tau_V),R_\beta(W,T_W)
\bigr).
\]
A linear map $f\colon V\to W$ is a morphism $L_\beta(V,\tau_V)\to (W,T_W)$ in \(\Loc(_\kk\Vect)\) if and only if
$(f\otimes f)
\left(
\operatorname{span}_\kk\langle \beta_V(\tau_V)\rangle
\right)
\subseteq T_W.
$
Since the source subspace is generated by tensors \(v\otimes w\) with
\((v,w)\in\tau_V\), this is equivalent to requiring that
$f(v)\otimes f(w)\in T_W
$ for all \((v,w)\in\tau_V\). But this condition is precisely $(f(v),f(w))\in \beta_W^{-1}(T_W)$ for all \((v,w)\in\tau_V\), which says that 
$f\colon (V,\tau_V)\to R_\beta(W,T_W)$ is a morphism in \({}_\kk \mathbf{LocVect}\).
Thus the two hom-sets are naturally identified, and hence
$L_\beta\dashv R_\beta$.

The unit of the adjunction at \((V,\tau_V)\) is the identity
linear map
\[
(V,\tau_V)
\longrightarrow
R_\beta L_\beta(V,\tau_V)
=
\left(
V,\beta_V^{-1}
\operatorname{span}_\kk\langle \beta_V(\tau_V)\rangle
\right),
\]
which is well-defined because $\tau_V \subseteq \beta_V^{-1}
\operatorname{span}_\kk\langle \beta_V(\tau_V)\rangle$.
The counit at \((W,T_W)\) is the identity linear map
$L_\beta R_\beta(W,T_W) = \left(W,\operatorname{span}_\kk \langle \beta_W(\beta_W^{-1}(T_W))\rangle\right)\to (W,T_W),$
which is well-defined because
$\operatorname{span}_\kk
\langle
\beta_W(\beta_W^{-1}(T_W))
\rangle
\subseteq T_W$.
The triangular identities follow immediately since both unit and counit are
identity maps on the underlying vector spaces.
\end{proof}
The functor adjunction allows us to relate the notion of locality vector space from \cite{CGPZ} to elements in $\Loc(_\kk \Vect)$, i.e. categorical localities.
To this end, we recall now the following well-known result (see \cite[Theorem 1.1]{MR1921816}). 
\begin{lemma} 
	\label{thm:adjoints}
	Let $\CatA$ and $\CatB$ be two categories, and 
	$L \colon \CatA \to \CatB$ and $R :\CatB \to \CatA$ two functors. 
	Assume that $L$ is left adjoint to $R$. 
	Let $\Aus(L,R)$ (resp., $\Bas(L,R)$) be the full subcategory of $\CatA$ (resp., $\CatB$) formed by all objects $X$ (resp., $Y$) satisfying that the natural morphism $X \to R(L(X))$ (resp., $L(R(Y)) \to Y$) induced from the adjunction is an isomorphism. 
	Then $L$ and $R$ restrict to quasi-inverse functors $L|_{\Aus(L,R)} \colon \Aus(L,R) \to \Bas(L,R)$ and $R|_{\Bas(L,R)} \colon \Bas(L,R) \to \Aus(L,R)$, respectively.
\end{lemma}	
The full subcategory $\Aus(L,R)$ of $\CatA$ is called the \textbf{\textcolor{myblue}{Auslander class}} and the full subcategory $\Bas(L,R)$ of $\CatB$ is called the \textbf{\textcolor{myblue}{Bass class}} of the adjoint pair $(L,R)$. 

We use the functors discussed in this and the previous section to relate the two notions of locality. 
First, the functor \(F\colon\Set\to {}_\kk\Vect\) assigning to a set its free $\kk$-vector space induces
\[
\Loc_\ell(F)\colon \Loc(\Set)\to\Loc(_\kk\Vect), (X,\tau)\mapsto \left(\kk^{(X)},\operatorname{span}_\kk\{[x]\otimes [y] \colon (x,y)\in\tau_X\}\right).
\]
This linearisation procedure lies behind the construction of a locality vector space from a locality base described in Example \ref{example:vect-span}. 
Second, for a set-based locality vector space $(V,\tau_V)\in {}_{\Bbbk}\mathbf{LocVect}$ (see Example \ref{example:locvect}), one has the same-underlying-vector-space linearisation
\[
L_\beta(V,\tau_V)
=
\left(V,
\operatorname{span}_\kk\{v\otimes w:(v,w)\in\tau_V\}\right).
\]
The next example shows that the functor adjunction $L_\beta\dashv R_\beta$ does not induce a equivalence of categories. For our purposes the point is that there is no natural equivalence between the categorical definition of locality vector spaces and the definition of locality vector spaces put forward in \cite{CGPZ}.

\begin{example}\label{ex:loc-notinimage}
Let $\kk=\R$ and let $V=\R^2$ with basis $e_1,e_2$. Consider the three subspaces
\begin{align*}
L_1=\R e_1,\qquad
L_2=\R e_2,\qquad
L_3=\R (e_1+e_2).
\end{align*}
Define a symmetric relation $\tau\subseteq V\times V$ by declaring
\begin{align*}
v\perp_\tau w :\Leftrightarrow \text{either } v=0, \text{ or } w=0 \text{ or there exists } i\in\{1,2,3\} \text{such that }v,w\in L_i.
\end{align*}
Thus two non-zero vectors are local when they lie on the same one of the three lines $L_i$.
We check that $(V,\tau)$ is a set-based locality vector space. For $v\in V$, consider the set
\begin{align*}
v^{\circ}:=\{w\in V: v\perp_\tau w\}.
\end{align*}
Then $0^{\circ}=V$. If \(0\neq v\in L_i\), then $v^{\circ}=L_i$.
If \(v\notin L_1\cup L_2\cup L_3\), then
$v^{\circ}=\{0\}$.
Hence the polar of any subset \(S\subseteq V\),
\[
S^{\circ}:=\bigcap_{v\in S}v^{\circ},
\]
is an intersection of subspaces among $V, L_1, L_2, L_3, \{0\}$. 
Therefore \(S^{\circ}\) is always a vector subspace of \(V\). Thus $(V,\tau) \in {}_{\Bbbk}\mathbf{LocVect}$.

This locality does not arise from a categorical locality
$T\subseteq V\otimes V$ via pullback along the canonical bilinear map
$\beta_V\colon V\times V\longrightarrow V\otimes V, \beta_V(v,w)= v\otimes w.$
Suppose, for contradiction, that there exists a vector subspace
$
T\subseteq V\otimes V
$ such that
$\tau=\beta_V^{-1}(T)$.
Since
$\{(e_1,e_1), (e_2,e_2), (e_1+e_2,e_1+e_2)\} \subseteq \tau$, we have
$\{e_1\otimes e_1,e_2\otimes e_2, (e_1+e_2)\otimes(e_1+e_2)\}\subseteq T$.
Now \(T\) is a linear subspace, it follows that
\[
(e_1+e_2)\otimes(e_1+e_2)
-
e_1\otimes e_1
-
e_2\otimes e_2
\in T.
\]
Expanding the left-hand side gives
$e_1\otimes e_2+e_2\otimes e_1\in T$.
Consequently,
\[
(e_1+2e_2)\otimes(e_1+2e_2)
=
e_1\otimes e_1
+
2(e_1\otimes e_2+e_2\otimes e_1)
+
4e_2\otimes e_2
\in T.
\]
Therefore
$(e_1+2e_2,e_1+2e_2)\in \beta_V^{-1}(T)=\tau$.
But \(e_1+2e_2\) does not belong to any of the three distinguished lines
$L_i, i=1,2,3.$ Hence, by definition of $\tau$, $(e_1+2e_2,e_1+2e_2)\notin \tau$, a contradiction.

Therefore there is no vector subspace
$T\subseteq V\otimes V$ such that
$\tau=\beta_V^{-1}(T)$. 
Thus \((V,\tau)\) is a set-based locality vector space which is not representable by an object of
$\Loc(\Vect_\mathbb R)$ via $R_\beta$.
\end{example}

\begin{example} 
Let $V=\R^2$ with basis $e_1,e_2$, and consider the subspace 
\[ T := \mathrm{span}_\R \{e_1\otimes e_2-e_2\otimes e_1\} \subseteq V\otimes V. \]
Since the tensor flip acts on $T$ by multiplication by $-1$, the pair $(V,T)$ is an object of $\Loc(_\R\Vect)$. Note that $T$ contains no nonzero decomposable tensors: For $ v=ae_1+be_2, w=ce_1+de_2$ if 
\[ v\otimes w = \lambda(e_1\otimes e_2-e_2\otimes e_1). \] 
Comparing coefficients gives $ac=bd=0, ad=\lambda, bc=-\lambda$. 
If $\lambda\neq0$, then $a,b,c,d$ are all nonzero, contradicting $ac=bd=0$. Hence $\lambda=0$, so $v\otimes w=0$.
As every categorical locality in the image of $L_\beta$ is spanned by decomposable tensors and $T$ does not contain nonzero decomposable tensors, $(V,T)$ is not in the image of $L_\beta$. 
\end{example}

\begin{remark}
We continue with the general setting of \zcref{la:new_adjunction}. 
	By \zcref{thm:adjoints}, the functors 
	$R_\beta \colon \Loc({}_{\kk}\Vect) \to {}_\kk\mathbf{LocVect}$ 
	and $L_\beta\colon {}_\kk\mathbf{LocVect} \to \Loc({}_{\kk}\Vect)$ 
	restrict to equivalences 
	$$R_\beta |_{\Bas} \colon \Bas\Big(L_\beta,R_\beta\Big)\to \Aus\Big(L_\beta,R_\beta\Big) \text{ and }
  L_\beta|_{\Aus}\colon  \Aus\Big(L_\beta,R_\beta\Big)\to \Bas\Big(L_\beta,R_\beta\Big)$$  respectively 
	between the Auslander class and the Bass class of the adjoint pair. 

As noted in the proof of \zcref{la:new_adjunction} for given $(V,T_{V}) \in \Loc({}_{\Bbbk}\Vect)$, $T_{V} \supseteq \operatorname{span}_{\Bbbk} \langle \beta_{V}(\beta_{V}^{-1}(T_{V}))  \rangle $ always holds, and, given $(V,\tau_{V}) \in {}_{\Bbbk}\mathbf{LocVect}$, we always have $\tau_{V} \subseteq \beta_{V}^{-1} (\operatorname{span}_{\Bbbk} \langle \beta_{V}(\tau_{V})\rangle)$. Hence, we can identify the full subcategories 
  	\begin{align*}
    \Bas\Big(L_\beta,R_\beta\Big) = \Big\{ (V,T_{V}) \in \Loc({}_{\Bbbk}\Vect) : T_{V} = \operatorname{span}_{\Bbbk} \big\langle \beta_{V}\big(\beta_{V}^{-1}(T_{V})\big)  \big\rangle \Big\}  \subseteq \Loc(_\kk \Vect) \\
    \text{and }  \Aus\Big(L_\beta,R_\beta\Big) = \Big\{ (V,\tau_{V}) \in {}_{\Bbbk}\mathbf{LocVect} : \tau_{V} = \beta_{V}^{-1} \big(\operatorname{span}_{\Bbbk} \big\langle \beta_{V}(\tau_{V})\big\rangle\big)  \Big\}  \subseteq {}_{\Bbbk}\mathbf{LocVect}, 
    \end{align*}
    cf. Example \ref{ex:locaVS_new}, and \zcref{example:locvect}.
\end{remark}

\begin{remark} 
The adjunction $L_\beta\dashv R_\beta$ gives a useful interpretation of the failure of representability in \zcref{ex:loc-notinimage}. Applying $L_\beta$ to the locality $\tau$ gives $L_\beta(V,\tau) = (V,T)$, where  \begin{align*} T &= \operatorname{span}_{\mathbb R} \left\{ e_1\otimes e_1,\, e_2\otimes e_2,\, (e_1+e_2)\otimes(e_1+e_2) \right\} = \operatorname{span}_{\mathbb R} \left\{ e_1\otimes e_1,\, e_2\otimes e_2,\, e_1\otimes e_2+e_2\otimes e_1 \right\} \\ &= \operatorname{Sym}^2(V). 
\end{align*} Consequently, $R_\beta L_\beta(V,\tau) = (V,\widetilde\tau)$, where $v\mathrel{\widetilde\tau}w \Leftrightarrow v\otimes w\in\operatorname{Sym}^2(V)$. For elementary tensors, this condition is equivalent to $v\otimes w=w\otimes v$, and hence to linear dependence of $v$ and $w$. Thus $v\mathrel{\widetilde\tau}w \Leftrightarrow \dim\operatorname{span}\{v,w\}\leq1$.
In other words, $\widetilde\tau$ declares two vectors local whenever they lie on any common line through the origin, whereas $\tau$ permits only the three distinguished lines $L_1,L_2,L_3$. Therefore $\tau\subsetneq\widetilde\tau$, so the unit $(V,\tau)\to R_\beta L_\beta(V,\tau)$ is not an isomorphism.

Moreover, we have $ \operatorname{span}\beta_V(\widetilde{\tau}) = \operatorname{span}\{v\otimes v:v\in V\} = \operatorname{Sym}^2(V)$. 
Thus $L_\beta(V,\widetilde{\tau})=(V,T)$ and $R_\beta(V,T)=(V,\widetilde{\tau})$.
Hence $(V,\widetilde{\tau})$ belongs to the Auslander class and $(V,T)$ belongs to the Bass class.
\end{remark}

The following examples show that, in many interesting cases, our localities will lie in either the corresponding Auslander class or the Bass class, so we do not need to distinguish between the respective object lying in ${}_{\Bbbk}\mathbf{LocVect}$ or in $\Loc({}_{\Bbbk}\Vect)$. 

\begin{example} 
\label{example:locvect4} 
We continue with \zcref{example:vect-span}. 
Let $X$ be a set with a locality $\tau_{X} \subseteq X \times X$, 
and let $V = \operatorname{span}_{\Bbbk} \langle X \rangle$. 
Recall the locality $\tau_{V}$ on the underlying set of $V$ defined in \zcref{example:vect-span}.  
It is easy to see that $(V,\tau_{V}) \in {}_{\Bbbk}\mathbf{LocVect}$. 
Moreover, we claim that $(V,\tau_{V})$ lies in the Auslander class $\Aus\Big(L_\beta,R_\beta\Big)$, \textit{i.e.} 
$\tau_{V} \supseteq \beta_{V}^{-1} (\operatorname{span}_{\Bbbk} \langle \beta_{V}(\tau_{V})\rangle)$.

Before proving this, 
let $T_{V} = \operatorname{span}_{\Bbbk} \langle \beta_{V}(\tau_{V}) \rangle \subseteq V \otimes V$. 
Note that $\beta_{V}(\tau_{X})$ is a basis of $T_{V}$ so that $T_{V} =\operatorname{span}_{\Bbbk} \langle\beta_V(\tau_X) \rangle$, where we consider as usual $\tau_{X} \subseteq X \times X \subseteq V \times V$, 
which in particular implies that 
$\Loc_{\mathcal{l}}(F)(X,\tau_{X}) = (V, T_{V})$ (see \zcref{example:set.vect}). 

Let $(v,w) \in V \times V$ such that 
$v \otimes w = \beta_{V}(v,w) \in T_{V}$. 
To conclude, we need to show that 
$(v,w) \in \tau_{V}$. 
Since $\beta_{V}(\tau_{X})$ is a basis of $T_{V}$, 
\[     v \otimes w = \sum_{(x,y) \in X \times X} \lambda_{x,y} x \otimes y    \]
such that $\lambda_{x,y} \in \Bbbk$ 
vanishes if $(x,y) \notin \tau_{X}$.
On the other hand, since $\beta_{V}(X \times X)$ is a basis of $V \otimes V$ and
\[     v \otimes w = \sum_{x \in X} \sum_{y \in X} v_{x} w_{y} x \otimes y,     \]
we conclude that $\lambda_{x,y} = v_{x} w_{y}$ for all $x, y \in X$. 
The condition $\lambda_{x,y} = 0$ 
if $(x,y) \notin \tau_{X}$ is equivalent to $\operatorname{supp}(v) \times \operatorname{supp}(w) \subseteq \tau_{X}$, \textit{i.e.} $(v,w) \in \tau_{V}$, as was to be shown.

\zcref{thm:adjoints} tells us that $(V, T_{V}) = \Loc_{\mathcal{l}}(F)(X,\tau_{X})$ lies in the Bass class $\Bas\Big(L_\beta,R_\beta\Big)$.
\end{example}

\begin{example}
\label{example:dist2}
Let $V = \mathscr{D}'(M,E)$ denote the vector space of distributions on a (Hausdorff paracompact finite dimensional real smooth) manifold $M$ with values in a (finite dimensional smooth) vector bundle $E$ with the locality $\tau_{V}$ defined in \zcref{example:dist}. 
We claim that $V$ lies in the Auslander class $\Aus\Big(L_\beta,R_\beta\Big)$. 
 Indeed, to show this it suffices to prove that $\tau_{V} \supseteq \beta_{V}^{-1} (\operatorname{span}_{\Bbbk} \langle \beta_{V}(\tau_{V})\rangle)$. 
Take $(f,g) \in V \times V$ such that $f \otimes g \in \operatorname{span}_{\Bbbk} \langle \beta_{V}(\tau_{V})\rangle$, \textit{i.e.} 
$f \otimes g = \sum_{i \in I} f_{i} \otimes g_{i}$, with $I$ a finite set $f_{i}, g_{i} \in V$ for $i \in I$, and
\[     \operatorname{WF}(f_{i} \boxtimes g_{i}) \cap \big\{ (p,p,v,-v) : p \in M, v \in T^{*}_{p}M \big\} = \emptyset,     \]
 for all $i \in I$. 
 We will show that $(f,g) \in \tau_{V}$.  Under the canonical bilinear map $\mathscr{D}'(M,E)\times \mathscr{D}'(M,E)\to \mathscr{D}'(M\times M,E\boxtimes E)$, the equality in the algebraic tensor product is evaluated as an equality of distributions on $M\times M$. We then use the standard estimate $\operatorname{WF}(\sum_i u_i)\subseteq \bigcup_i \operatorname{WF}(u_i)$ to obtain
\[     
\operatorname{WF}(f \boxtimes g) \subseteq \bigcup_{i \in I} \operatorname{WF}(f_{i} \boxtimes g_{i}),
\]
From this, we conclude that 
\[     \operatorname{WF}(f \boxtimes g) \cap \big\{ (p,p,v,-v) : p \in M, v \in T^{*}_{p}M \big\} = \emptyset,     \]
\textit{i.e.} $(f,g) \in \tau_{V}$, as was to be shown. 
\end{example}

\begin{example}\label{findim_HS}
For the following we have to restrict to $\Bbbk =\mathbb{R}$. Let now $V$ be a real Hilbert space endowed with inner product $\gamma \colon V \times V \to \R$. 
Moreover, recall the locality $\tau_{V}$ on the underlying set of $V$ given in \zcref{example:orth}. 
It is easy to see that $(V,\tau_{V}) \in {}_{\Bbbk}\mathbf{LocVect}$. 
Recall that in ${}_{\Bbbk}\Vect$ we are taking the algebraic tensor product which is fine in the algebraic setting but see \zcref{rem:inf_dim_Hilbert} below. 
Let us investigate whether $(V,\tau_{V})$ is contained in $\Aus\Big(L_\beta,R_\beta\Big)$, \textit{i.e.} 
$\tau_{V} = \beta_{V}^{-1} (\operatorname{span}_\R \langle \beta_{V}(\tau_{V})\rangle)$ (where the inclusion "$\subseteq$" is trivially satisfied). 

Denote by $\overline{\gamma}_{\text{alg}} \colon V \otimes V \to \R, \overline{\gamma}_{\text{alg}}(v\otimes w):=\gamma(v,w)$ the linear map induced by the tensor product. Set $T_{V} = \ker \overline{\gamma}_{\text{alg}} \subseteq V \otimes V$. From $\bar{\gamma}_{\text{alg}} \circ \beta_{V} = \gamma$ we already know that $T_{V} \supseteq \beta_{V}(\tau_{V})$, which implies that 
$T_{V} \supseteq \operatorname{span}_{\R}\langle \beta_{V}(\tau_{V})\rangle$. We shall now establish the converse inclusion.

Let $V$ first be finite-dimensional with $\text{dim } V = n$. We note that then $T_{V}$ has dimension $n^{2}-1$. Moreover, given an orthonormal basis $\{ v_{i} : i \in I \}$ of $V$, with $I$ a set of indices including $1$, the set 
\begin{align}\label{eq:ortho_base}
\big\{ v_{i} \otimes v_{j} : i,j \in I \text{ different} \big\} \cup \big\{ (v_{1} + v_{i}) \otimes (v_{1} - v_{i}) : i \in I \setminus \{ 1 \} \big\} \subseteq \beta_{V}(\tau_{V})      \end{align}
is linearly independent, which implies that $\operatorname{span}_{\mathbb{R}}\langle \beta_{V}(\tau_{V})\rangle$ has dimension at least $n^{2}-1$. 
Since $T_{V} \supseteq \beta_{V}(\tau_{V})$, it follows that $T_{V} = \operatorname{span}_{\mathbb{R}}\langle \beta_{V}(\tau_{V})\rangle$. 

Let now $V$ be infinite-dimensional and $\mathfrak{t} \in T_V$. As we are working with the algebraic tensor product $\mathfrak{t}=\sum_{i,j=1}^n \alpha_{i,j} x_i \otimes y_j$ for finitely many elements $x_i,y_j$ from $V$. We consider the subspace $W:=\operatorname{span}_\R \{x_i,y_j : 1\leq i,j \leq n\}$. 
The canonical inclusion $W\otimes W \to V\otimes V$ is injective since tensor products of vector spaces over a field preserve monomorphisms, hence we can identify $\mathfrak{t} \in W\otimes W$ and $W$ is a finite dimensional Hilbert space with respect to the restriction of $\gamma$. Choose an orthonormal basis $v_i$ for $W$. By the finite dimensional argument above, $\mathfrak{t}$ is contained in the span of the elements \eqref{eq:ortho_base} and thus by the above $\mathfrak{t} \in \operatorname{span}_{\mathbb{R}}\langle \beta_{V}(\tau_{V})\rangle$. So also in this case we have $T_V=\operatorname{span}_{\mathbb{R}}\langle \beta_{V}(\tau_{V})\rangle$.

We  now want to show $\tau_{V} \supseteq \beta_{V}^{-1}(T_{V})$. 
Let $(v,w) \in V \times V$ such that 
$v \otimes w = \beta_{V}(v,w) \in T_{V}$. 
Then, 
$0 = \bar{\gamma}_{\text{alg}}(v \otimes w) = \bar{\gamma}_{\text{alg}}(\beta_{V}(v,w)) = \gamma(v,w)$ tells us that $(v,w) \in \tau_{V}$, as was to be shown and we conclude that $(V,\tau_V)$ is contained in the Auslander class.
\end{example}

\begin{remark}\label{rem:inf_dim_Hilbert}
If $V$ is an infinite-dimensional Hilbert space a corresponding topological theory would require replacing the algebraic tensor product by a suitable completed tensor product, \cite{Ryan02}, and constructing a new adjunction in an appropriate category of topological vector spaces. For Hilbert spaces, a natural candidate is the Hilbert tensor product (cf. \cite[4.2]{Ryan02}) ; for the meromorphic-germ example \zcref{sect:mero}, a locally convex completed tensor product would be more appropriate. We do not know whether \zcref{findim_HS} generalises to a topological category.
\end{remark}

\section{Summability of locality morphisms}
\label{sect:summability}
In this section we  investigate the consequences of constructing categorical localities for categories equipped with more structure. Namely, we are interested in the case where linear and algebraic structures such as (Lie) algebras can be defined for the underlying  categories.
In this section we shall always make the following assumptions on $\CatC$:
\begin{definition}\label{defn:linear_smc}
A \textbf{\textcolor{myblue}{$\kk$-linear symmetric monoidal category}} is a symmetric
monoidal category $\CatC$ whose hom-sets are
$\kk$-vector spaces such that composition and the tensor product of morphisms
$\Hom_\CatC(X,Y)\times\Hom_\CatC(X',Y')\to\Hom_\CatC(X\otimes_\CatC X',Y\otimes_\CatC Y')$
are $\kk$-bilinear, i.e.\ $\CatC$ is a symmetric monoidal ${}_\kk\Vect$-enriched
category in the sense of \cite{Kelly82}.
\end{definition}

\begin{remark}
Bilinearity of $\otimes_\CatC$ on morphisms is not automatic: $({}_\kk\Vect,\oplus,0)$ is
symmetric monoidal with linear hom-spaces, but $\oplus$ is not bilinear on morphisms.
Every symmetric tensor category in the sense of \cite[Section 4.1]{EaGaNaO15} is
$\kk$-linear symmetric monoidal, but not conversely: ${}_\kk\Vect$ (including
infinite-dimensional spaces), our main example, is neither locally finite nor rigid, i.e. not a tensor category in the sense of loc.cit.
\end{remark}
A morphism $(X, T_X)\to (Y,T_Y)$ in $\Loc (\CatC)$ is a morphism $f \in \Hom_{\CatC}( X, Y)$ such that $f\otimes_{\CatC }f$ restricts to the localities $T_X,T_Y$. The condition on locality morphisms is not linear and in particular does not generate a linear structure on the hom-sets of the locality category as the next example shows.
\begin{example}\label{ex:loc_not_linear}
Consider the locality discussed in \zcref{findim_HS} for a finite dimensional Hilbert space, now specialised to $(V=\R^2,\gamma)$ with orthonormal base $e_1,e_2$. We have 
$$T_V=\mathrm{ker}(\overline{\gamma})=\text{span }\{e_1\otimes e_2,e_2\otimes e_1, e_1\otimes e_1 -e_2 \otimes e_2\}$$
We consider $f=\id_{\R^2}$ and let $g\colon \R^2\to \R^2$ be the reflection $g(e_1)=e_2,g(e_2)=e_1$. Both maps are isometries and as $T_V$ is symmetric they restrict to the locality and thus are locality morphisms.
We now compute 
\begin{align*}
(f+g)\otimes(f+g)(e_1\otimes e_2)=e_1\otimes e_2 + e_2\otimes e_2 + e_1\otimes e_1 + e_2\otimes e_1 =(e_1+e_2)\otimes (e_1+e_2)
\end{align*}
but the inner product yields $\overline{\gamma}((e_1+e_2)\otimes (e_1+e_2))=\gamma(e_1+e_2,e_1+e_2)=2\neq 0$, i.e. $(e_1+e_2)\otimes (e_1+e_2)\not \in T_V$. Hence, $f+g$ is not a locality morphism as the contribution of the cross terms $f \otimes g$ are not controlled by orthogonality.
\end{example}
Thus,   the locality category of a linear and symmetric monoidal category $\CatC$ is not expected to be a linear category. In general there is no canonical way to "linearise" a locality category. In particular, this means that the category $\Loc (\CatC)$ is \textbf{NOT} canonically enriched in $\Loc (\Vect)$.

\begin{definition}\label{defn:summability}
  Let \(\CatC\) be a $\kk$-linear symmetric monoidal category. We say that a pair of locality morphisms \(f,g\in\Hom_{\Loc(\CatC)}(\mathbf{X},\mathbf{Y})\) is \textbf{\textcolor{myblue}{summable}} if \(f\otimes_\CatC g\) restricts to \(T_X\) and \(T_Y\).
  In other words, this corresponds to the existence of a morphism \(\left.f\otimes_\CatC g\right|_{T_X}^{T_Y}\colon T_X\to T_Y\) such that the following diagram commutes:
  \begin{equation}\label{diag:sum}
    \begin{tikzcd}
      T_X\rar{i_X}\ar[d, "\left.f\otimes_\CatC g\right|_{T_X}^{T_Y}"']&X\otimes_\CatC X\dar{f\otimes_\CatC g}\\
      T_Y\rar{i_Y}&Y\otimes_\CatC Y
    \end{tikzcd}.
  \end{equation}
\end{definition}
At first sight there is an asymmetry in this definition, since we only require that \(f\otimes_\CatC g\) restricts and not \(g\otimes_\CatC f\).
The latter is however automatic, given that \(\tau_{X,X}\) always restrict to \(T_X\) and itself and \(g\otimes_\CatC f = \tau_{Y,Y}\circ(f\otimes_\CatC g)\circ\tau_{X,X}\).

\begin{lemma}\label{lem:sum}
  Let \((\CatC,+_\CatC)\) be a $\kk$-linear monoidal category. If the morphisms
  \(f,g\in\Hom_{\Loc(\CatC)}(\mathbf{X},\mathbf{Y})\) are summable then \(f+g\) lies in \(\Hom_{\Loc(\CatC)}(\mathbf{X},\mathbf{Y})\). 
\end{lemma}

\begin{proof}
  Assuming that \(f,g\in\Hom_{\Loc(\CatC)}(\mathbf{X},\mathbf{Y})\) are summable, then the morphisms \(f\otimes_\CatC f,g\otimes_\CatC g,f\otimes_\CatC g\) and \(g\otimes_\CatC f\) restrict to \(T_X\) and \(T_Y\).
  Thus, by bilinearity of composition with respect to \(+_\CatC\) the tensor square of the sum \(f+_\CatC g\) restricts to \(T_X\) and \(T_Y\) via
  \[
    \left.f\otimes_\CatC f\right|_{T_X}^{T_Y}+_\CatC\left.g\otimes_\CatC g\right|_{T_X}^{T_Y}+_\CatC\left.f\otimes_\CatC
          g\right|_{T_X}^{T_Y}+_\CatC\left.g\otimes_\CatC f\right|_{T_X}^{T_Y}.\qedhere
  \]
\end{proof} 
As we saw in \zcref{ex:loc_not_linear}, the morphisms in the pair $(\id_{\R^2}, g)$ in the example are not summable (where
$\R^2$ is endowed with the locality induced by the orthogonality relation) and consequently their sum is not in $\Loc (\Vect)$.  

 \begin{lemma}\label{lem:summability_more}
     Let $\CatC$ be a $\kk$-linear symmetric monoidal category and $f,g,h \in \Hom_{\Loc(\CatC)}(\mathbf{X},\mathbf{Y})$. If the pairs \((f,g), (g,h), (f,h)\) are summable then \((f+_\CatC g, h)\) and \((f,g+_\CatC h)\) are summable.
     Moreover, in this case \((f+_\CatC g)+_\CatC h=f+_\CatC(g+_\CatC h)\).
\end{lemma}

\begin{proof}
Note first that associativity of the addition follows directly from associativity of the addition in the linear category $\CatC$ as long as the sums make sense as locality morphisms. 
Hence, it suffices to check that under the hypotheses, \(f+_\CatC g\) and \(h\) are summable.
Note that by bilinearity
\[
    ((f+_\CatC g)\otimes_\CatC h)\circ i_X = (f\otimes_\CatC h)\circ i_X +_\CatC (g\otimes_\CatC h)\circ i_X
\]
hence \(f+_\CatC g\) and \(h\) are summable. 
\end{proof}
\begin{remark}
    Note that in general, if \(f_1,\dotsc,f_n\) are locality morphisms, requiring that all \(\tfrac{n(n-1)}{2}\) pairs \((f_i,f_j)\) for \(1\le i<j\le n\) are summable implies that the sum \(\sum_{i=1}^nf_i\) is a locality morphism. This therefore is a meaningful restriction as it gives a sufficient summability condition and none of them is automatic in general. Depending on the morphisms involved, due to cancellation of cross terms, the condition might not be necessary. 
\end{remark}

The following definition and proposition emanates from discussions between the second author and Ko Sanders whom we would like to thank.

\begin{proposition} Let \((\CatC,+_\CatC)\) be a $\kk$-linear category. 
 The set
\[\mathrm{End}_{s\Loc(\CatC)}(\mathbf{X}):=\{f\in \Hom_{\Loc(\CatC)}(\mathbf{X},\mathbf{X}) \colon (f, \mathrm{id}_X)  \text{is summable}\},\]
of locality endomorphisms of $\mathbf{X}$ which are summable with the identity morphism forms a vector space. We call these morphisms {\color{myblue}\bf  strong  locality morphisms} of $\mathbf{X}$.
\end{proposition}

\begin{proof} Let $f,g\in \operatorname{End}_{\mathrm{sLoc}(\CatC)}(\mathbf{X})$. By definition, $f\otimes\id_X$ and $g\otimes\id_X$ restrict to $T_X$. Since the locality $T_X$ is symmetric, also $\id_X\otimes f$ and $\id_X\otimes g$ restrict to $T_X$. Now $f\otimes g = (f\otimes\id_X) \circ (\id_X\otimes g)$.
Hence $f\otimes g$ restricts to $T_X$, so the pair $(f,g)$ is summable. By \zcref{lem:sum}, every linear combination $\lambda f+\mu g$ is therefore a locality morphism. Furthermore, \[ (\lambda f+\mu g)\otimes\id_X = \lambda(f\otimes\id_X) + \mu(g\otimes\id_X) \] restricts to $T_X$, since both summands do. Thus $\lambda f+\mu g$ belongs to $\operatorname{End}_{\mathrm{sLoc}(\CatC)}(\mathbf{X})$.
The zero endomorphism is clearly summable with $\id_X$. Hence $\operatorname{End}_{\mathrm{sLoc}(\CatC)}(\mathbf{X})$ is a vector space.
\end{proof}

The following result shows that strong locality severely restricts the type  of morphisms under consideration.
\begin{proposition} 
Let $V$ be a finite-dimensional real Hilbert space with categorical locality $T_V=\ker(\bar\gamma)$, cf. \zcref{findim_HS}. 
Then \[ \operatorname{End}_{s\Loc(_\R\Vect)}(V,T_V) = \mathbb R\,\id_V. \] 
\end{proposition}

\begin{proof}
Recall from \zcref{findim_HS} that the categorical locality is a Bass class object  given by
\[ T_V=\ker(\bar\gamma) \subseteq V\otimes V, \text{ where } \bar\gamma(v\otimes w)=\gamma(v,w). \] 
The corresponding set-based locality  under the adjunction $L_\beta\dashv R_\beta$ is in the Auslander class and given by the orthogonality relation. 
Consider now a strong locality morphism $f$. Then $(f\otimes\id_V)(T_V)\subseteq T_V$. Hence \[ \gamma(v,w)=0 \Rightarrow \gamma(f(v),w)=0. \Rightarrow v^\perp\subseteq f(v)^\perp\] 
Taking orthogonal complements yields $f(v)\in(v^\perp)^\perp = \operatorname{span}(v)$.  Thus every nonzero vector is an eigenvector of $f$. Since $f$ is linear, the corresponding eigenvalue is constant, and therefore $f=\lambda\id_V$ is a homothety for some scalar $\lambda$. Conversely, every homothety clearly preserves $\ker(\bar\gamma)$ and is strong.
\end{proof}

\subsection{Locality-enriched categories}

The failure of $\Loc(\CatC)$ to inherit the linear enrichment of $\CatC$ suggests that the appropriate replacement is to extend the category $\Loc(\CatC)$ to achieve an enrichment over a category of locality vector spaces. We now indicate such a framework following the notion of enriched categories (in the language of \cite{Kelly82}, a $\mathcal{V}$-category for a suitable monoidal category $\mathcal{V}$). For our purposes we will work with $\CatC$, a $\kk$-linear symmetric monoidal caegory.

\begin{definition}[hom-locality]\label{defn_homloc}
Given objects $X,Y$ of  $ \text{Ob} \CatC$ and 
objects $\mathbf{X}=(X,T_X),\mathbf{Y}=(Y,T_Y)$ of $\Loc(\CatC)$. we define two linear maps  
 $$\Psi_{X,Y} \colon \Hom_\CatC (X,Y)\otimes_\kk \Hom_\CatC(X,Y) \to \Hom_\CatC (T_X,Y\otimes Y),  \Psi_{X,Y} (f\otimes g) = (f\otimes g) \circ i_X,$$
 and the postcomposition with $i_Y$ (which is linear as $\CatC$ is a $\kk$-linear symmetric monoidal category)
 $$(i_Y)_*\colon \Hom_\CatC(T_X,T_Y)\to \Hom_\CatC (T_X,Y\otimes Y). h \mapsto i_Y \circ h.$$
Let us now define a linear subspace
\[
T_{X,Y}:=\Psi_{X,Y}^{-1}\bigl(\mathrm{im}(i_Y)_*\bigr)\subseteq \Hom_\CatC (X,Y)\otimes_\kk \Hom_\CatC(X,Y)
\]
\end{definition}

Note that every tensor and in particular every simple tensor in $T_{X,Y}$ factors through a morphism in $\Hom_{\CatC} (T_X,T_Y)$ by construction.

\begin{lemma}
For every $\mathbf{X},\mathbf{Y}\in \Loc(\CatC)$ with underlying objects $X,Y\in \CatC$, the pair $(\Hom_\CatC (X,Y), T_{X,Y})$  lies in  $\Loc(_\kk \Vect)$. 
\end{lemma}
\begin{proof}
Since $T_{X,Y}$ is defined as the inverse image of a linear subspace under a linear map, it is a $\kk$-linear subspace of the tensor square.
It remains to prove invariance under the tensor flip $\sigma_{X,Y}$.

By definition of localities, the braidings restrict to isomorphisms 
$\tau_{X} \colon T_X\to T_X, \tau_Y\colon T_Y\to T_Y$,
satisfying $i_Z\circ\tau_Z=\tau_{Z,Z}\circ i_Z,\ Z \in \{X,Y\}$. 
Pick $u $ in $T_{X,Y}$. By definition, there exists a morphism
$h\colon T_X\to T_Y$ such that $\Psi_{X,Y}(u)=i_Y\circ h$.
Writing $u=\sum_i f_i\otimes g_i$, we have $\sigma(u)=\sum_i g_i\otimes f_i$. Using naturality of the braiding, we compute that:
\begin{align*}
\Psi_{X,Y}(\sigma(u)) &= \sum_i (g_i\otimes f_i)\circ i_X = \sum_i (g_i\otimes f_i)\circ \tau_{X,X} \circ i_X \circ \tau_X = \tau_{Y,Y}\circ\left(\sum_i (f_i\otimes g_i) \circ i_X \right) \circ \tau_X \\
&= \tau_{Y,Y} \circ \Psi_{X,Y}(u)\circ \tau_X = \tau_{Y,Y} \circ i_Y \circ h \circ \tau_X = i_Y \circ \tau_Y \circ h \circ \tau_X.
\end{align*}
Thus $\Psi_{X,Y}(\sigma(u))$ factors through $i_Y$. Hence $\sigma(u)$ lies in $T_{X,Y}$ and the object is stable under the flip. Since the flip is involutive, this gives the reverse inclusion, whence $\sigma_(T_{X,Y})=T_{X,Y}$. This finishes the proof.
\end{proof}

\begin{definition} 
Let $(V,T_V)$ be an object of $\Loc(_\kk\Vect)$. An element $v\in V$ is called \textbf{\textcolor{myblue}{self-local}} if  $v\otimes v$ lies in $ T_V$. 
\end{definition}
Notice that the self-local elements of the hom-locality $( \Hom_{\CatC}(X,Y), T_{X,Y})$ are precisely the locality morphisms. Indeed, \[ f\in\Hom_{\Loc(\CatC)}(X,Y) \iff f\otimes f\in T_{X,Y}. \] 
Thus the hom-object of $\Loc(\CatC)$ is recovered as the self-local elements of the locality vector space \[ \underline{\Hom}(X,Y) := \bigl( \Hom_{\CatC}(X,Y), T_{X,Y} \bigr). \]
\begin{remark}
Note that if
$(f_1\otimes g),(f_2\otimes g)\in T_{X,Y}$, then for all scalars $\lambda_1,\lambda_2 \in \kk$
one has $(\lambda_1 f_1+\lambda_2 f_2)\otimes g\in T_{X,Y}$,
and similarly in the second variable. This follows from bilinearity of the tensor product on hom-spaces and from the fact that the relevant restriction condition is expressed by factorisation through the subobject $T_Y\hookrightarrow Y\otimes Y$.
Consequently, we could pull back $T_{X,Y}$ via the canonical mapping $\beta_{X,Y} \colon \Hom_{\CatC} (X,Y) \times \Hom_{\CatC} (X,Y) \to \Hom_{\CatC} (X,Y) \otimes_\kk \Hom_{\CatC} (X,Y)$ to obtain a relation on the cartesian product. This makes $\underline{\Hom}(X,Y)$ into a locality vector space in the sense that polars of subsets are vector subspaces, cf. \cite{CGPZ}.
\end{remark}

\begin{definition}
Let $\CatC$ be a $\kk$-linear symmetric monoidal category. A \textbf{\textcolor{myblue}{locality-enriched ambient category}} for $\Loc(\CatC)$ consists of a $\Loc(_\kk\Vect)$-enriched category $\mathcal{E}$ (cf. \cite{Kelly82}) whose objects coincide with those of $\Loc(\CatC)$ and the morphisms in $\Loc(\CatC)$ are the self-local elements in the enriched hom-objects of $\mathcal{E}$.
\end{definition}

\begin{definition}
Let $\CatC$ be a $\kk$-linear symmetric monoidal category. We define the \textbf{\textcolor{myblue}{ambient locality category}} $\Loc_{\mathrm{Amb}} (\CatC)$ as the category whose objects are the objects in $\Loc(\CatC)$.
For the hom-objects we take 
$$\underline{\Hom}_{\mathrm{Amb}}(\mathbf{X},\mathbf{Y})= (\Hom_\CatC (X,Y),T_{X,Y}) \in \Loc(_\kk \Vect).$$
Composition is given by the usual composition in $\CatC$.
\end{definition}

\begin{proposition}\label{prop:ambient_locality}
 The category $\Loc_{\mathrm{Amb}}(\CatC)$ is a locality-enriched ambient category for $\Loc (\CatC)$. The set of self-local morphisms between two objects recovers the morphism set of the category $\Loc(\CatC)$.
\end{proposition}

\begin{proof}
The identity morphism is self-local since $(\id_X\otimes \id_X)\circ i_X=i_X$ factors through $i_X$.

It remains to prove that composition is a morphism of hom-localities. Let
\[
u=\sum_i f_i\otimes f_i'\in T_{Y,Z},
\qquad
v=\sum_j g_j\otimes g_j'\in T_{X,Y}.
\]
By definition of the hom-localities, there are morphisms
$h_u\colon T_Y\to T_Z, h_v\colon T_X\to T_Y $ such that
\[ \sum_i(f_i\otimes f_i')\circ i_Y=i_Z\circ h_u
\text{ and } \sum_j(g_j\otimes g_j')\circ i_X=i_Y\circ h_v. \]
The compatibility of composition with the hom-localities follows essentially from the interchange law in the monoidal category $\CatC$, see \cite[VII.1]{MR1712872}, i.e. we obtain
\begin{align*}
\sum_{i,j}
((f_i\circ g_j)\otimes(f_i'\circ g_j'))\circ i_X 
&= \sum_i(f_i\otimes f_i') \circ \left(\sum_j(g_j\otimes g_j')\circ i_X\right) \\
&= \sum_i(f_i\otimes f_i')\circ i_Y\circ h_v =
i_Z\circ h_u\circ h_v.
\end{align*}
Hence the image factors through $T_Z$, and therefore composition sends
$T_{Y,Z}\otimes T_{X,Y}$ into $T_{X,Z}$.
Thus composition is a locality morphism. 

The enriched unit at $\mathbf{X}=(X,T_X,i_X)$ is $\eta_{\mathbf{X}}\colon \kk \rightarrow\Hom_{\CatC}(X,X), \lambda\mapsto\lambda\id_X$.
It is a locality morphism because $\id_X\otimes \id_X\in T_{X,X}$. Now $T_{X,X}$ is a vector subspace, whence $ \lambda(\id_X \otimes\id_X)\in T_{X,X}$ for every $\lambda$ and thus $\eta_X$ is a locality morphism.

The enriched associativity and unit axioms follow from the corresponding axioms for ordinary composition in $\CatC$ and the faithfulness of the forgetful functor $ \Loc(_\kk\Vect) \to {}_\kk\Vect$. Thus $\Loc_{\mathrm{Amb}}(\CatC)$ is enriched in $\Loc(_\kk\Vect)$.
Finally, an element $f\in\Hom_{\CatC}(X,Y)$ is self-local precisely when $f\otimes f\in T_{X,Y}$, which, by the definition of $T_{X,Y}$, is equivalent to $(f\otimes f)\circ i_X = i_Y\circ\widehat f$ for some $\widehat f\colon T_X\to T_Y$. This is exactly the condition that $f$ be a morphism in $\Loc(\CatC)$. Therefore the set of self-local morphisms is the morphism set in $\Loc(\CatC)$.
\end{proof}

The point of the construction is that while the category $\Loc(\CatC)$ is not enriched in $\Loc(_\kk \Vect)$, the ambient category $\Loc_{\mathrm{Amb}}(\CatC)$ is enriched in $\Loc(_\kk\Vect)$. While the morphism spaces in the ambient category are too big, in the sense that they contain all $\CatC$-morphisms, not only those which preserve locality, the morphism spaces carry a locality relation carving out summable morphisms.

\section{An obstruction to antisymmetrisation} \label{sect:obstruction}  Let $\CatC$ be a $\kk$-linear symmetric monoidal category. It is well known that in any $\kk$-linear symmetric monoidal category the antisymmetrisation of an associative algebra object defines a Lie algebra object (see e.g. \cite{EaGaNaO15,MR1712872}). More concretely, for an associative algebra object $(A,m,\eta)$ in $\CatC$, the antisymmetrisation of the multiplication, \[ \beta := m-m\circ\tau_{A,A}, \] defines a Lie bracket on $A$.
It is therefore natural to ask whether an associative algebra object in $\Loc({}_\kk\Vect)$ gives rise to a locality Lie algebra by this construction. 

The obstruction to this construction being possible in the locality category comes from the failure of locality morphisms to be closed under addition. If $m$ is a locality morphism, then $m\circ\tau_{A,A}$ is also a locality morphism. Nevertheless, their difference need not preserve locality, since the mixed terms arising from 
\[ \beta\otimes\beta = (m-m\circ\tau_{A,A}) \otimes (m-m\circ\tau_{A,A}) 
\] 
need not restrict to the prescribed locality. In particular, \zcref{lem:sum} shows that summability of $m$ and $-m\circ\tau_{A,A}$ is sufficient for $\beta$ to be a locality morphism, but such summability does not hold in general. The purpose of this section is to give an explicit counterexample, based on the universal enveloping algebra of a non-abelian Lie algebra. It shows that the classical commutator construction does not in general define a functor from associative algebra objects in $\Loc({}_\kk\Vect)$ to Lie algebra objects in $\Loc({}_\kk\Vect)$.

\begin{definition}\label{defn:loclie}
Let $\mathbf{L}=(L,T_L) \in\Loc(_\kk\Vect)$.  A \textbf{\textcolor{myblue}{locality Lie algebra}} is a pair $(\mathbf{L},\LB)$ consisting of a categorical locality $\mathbf{L}$ and a locality morphism $\LB \colon \mathbf{L}\otimes\mathbf{L} \to \mathbf{L}$
such that the underlying linear map $\LB\colon L\otimes L\to L$ defines a Lie algebra structure on $L$. A morphism of locality Lie algebras $f\colon(\mathbf{L},\LB_L) \to (\mathbf{M},\LB_M)$ is a locality morphism $f\colon\mathbf{L}\to\mathbf{M}$ whose underlying linear map is a Lie algebra morphism.
\end{definition} 

The term ``locality Lie algebra'' is not intended to mean an internal Lie algebra object in $\Loc(_\kk\Vect)$ (note also that it is different from the one used in \cite{CFLP25}). The latter category is not additive in general, so the usual Jacobi identity, written as a sum of three morphisms, need not be internally meaningful. In \zcref[cap]{defn:loclie}, locality compatibility is imposed categorically on the bracket, whereas antisymmetry and the Jacobi identity are required of the underlying linear map in $_\kk\Vect$.

In what follows, $\kk$ is a field with $\operatorname{char}(\kk)\neq2$, $\mathfrak g$ is a Lie
algebra over $\kk$, and $H:=U(\mathfrak g)$ is its universal enveloping algebra, with
product $m$, unit $\eta$, counit $\varepsilon$ and coproduct $\Delta$ determined by
\[
  \Delta(x)=x\otimes1+1\otimes x,\qquad \varepsilon(x)=0,\qquad x\in\mathfrak g .
\]
Recall that $H$ is a cocommutative Hopf algebra. We put $H^+:=\ker\varepsilon$. Since
$\varepsilon$ is an algebra morphism, $H^+$ is a two-sided ideal of $H$, and
$\mathfrak g\subseteq H^+$. For $a,b\in H$ we write $[a,b]:=ab-ba$; for $x,y\in\mathfrak g$
this is the Lie bracket $\LB[x,y]$. Let
\[
  \varsigma\colon (H\otimes H)\otimes(H\otimes H)\to(H\otimes H)\otimes(H\otimes H),\qquad
  \varsigma(a\otimes b\otimes c\otimes d)=a\otimes c\otimes b\otimes d,
\]
be the interchange isomorphism. 

If $\mathbf H=(H,T)$ is an object of
$\Loc({}_\kk\Vect)$, i.e.\ $T\subseteq H\otimes H$ is a $\tau_{H,H}$-invariant linear
subspace, then $\mathbf H\otimes\mathbf H=(H\otimes H,T_{H\otimes H})$ with
\[
  T_{H\otimes H}:=\varsigma(T\otimes T)\subseteq(H\otimes H)\otimes(H\otimes H),
\]
and a linear map $f\colon H\otimes H\to H$ is a locality morphism
$\mathbf H\otimes\mathbf H\to\mathbf H$ if and only if
$(f\otimes f)(T_{H\otimes H})\subseteq T$. 

For $t=\sum t'\otimes t''$ and
$s=\sum s'\otimes s''$ in $T$ we have
\[
  (m\otimes m)\varsigma(t\otimes s)=\sum t's'\otimes t''s''=ts ,
\]
the product of $t$ and $s$ in the algebra $H\otimes H$. Hence $m$ is a locality morphism
if and only if $T$ is closed under the product of $H\otimes H$.

\begin{lemma}\label{lem:minimal-locality}
Let $T\subseteq H\otimes H$ be a $\tau_{H,H}$-invariant subspace with
$\operatorname{im}\Delta\subseteq T$ that is closed under the product of the algebra
$H\otimes H$. Then
\[
  T\cap(H^+\otimes H^+)=\{0\} \iff T=\operatorname{im}\Delta .
\]
\end{lemma}

\begin{proof}
We use two facts.
\begin{enumerate}
  \item[(a)] $\ker(\id_H\otimes\varepsilon)=H\otimes H^+$. Indeed,
  $H=\kk1\oplus H^+$ gives $H\otimes H=(H\otimes\kk1)\oplus(H\otimes H^+)$, and
  $\id_H\otimes\varepsilon$ kills the second summand and maps $a\otimes1\mapsto a$
  injectively on the first.
  \item[(b)] $H\otimes H$ has no zero divisors. Indeed,
  $H\otimes H\cong U(\mathfrak g\oplus\mathfrak g)$ as algebras, and by the
  Poincar\'e--Birkhoff--Witt theorem a universal enveloping algebra over a field has
  no zero divisors (its associated graded algebra is a polynomial ring).
\end{enumerate}

``$\Leftarrow$'': If $\Delta(h)\in H^+\otimes H^+$, then by the counit axiom and (a),
$h=(\id_H\otimes\varepsilon)\Delta(h)=0$. Hence
$\operatorname{im}\Delta\cap(H^+\otimes H^+)=\{0\}$.

``$\Rightarrow$'': Assume $T\cap(H^+\otimes H^+)=\{0\}$ and let $t\in T$. We show
$t\in\operatorname{im}\Delta$. Put $h:=(\id_H\otimes\varepsilon)(t)$ and
$w:=t-\Delta(h)$. Since $T$ is a subspace and
$\Delta(h)\in\operatorname{im}\Delta\subseteq T$, we have $w\in T$. By the counit axiom,
$(\id_H\otimes\varepsilon)(w)=h-h=0$, so $w\in H\otimes H^+$ by (a). Applying the flip,
$\tau_{H,H}(w)\in T$ by flip-invariance, and $\tau_{H,H}(w)\in H^+\otimes H$.

Now consider the product $w\,\tau_{H,H}(w)$ in $H\otimes H$:
\begin{itemize}
  \item it lies in $T$, because $T$ is closed under multiplication;
  \item it lies in $H^+\otimes H^+$, because a product of an element of $H\otimes H^+$
  and an element of $H^+\otimes H$ has both tensor factors in the two-sided ideal $H^+$.
\end{itemize}
Hence $w\,\tau_{H,H}(w)\in T\cap(H^+\otimes H^+)=\{0\}$. By (b), $w=0$ or
$\tau_{H,H}(w)=0$, and since $\tau_{H,H}$ is bijective, $w=0$ in either case. Thus
$t=\Delta(h)\in\operatorname{im}\Delta$, so $T\subseteq\operatorname{im}\Delta$. The
reverse inclusion holds by assumption.
\end{proof}

\begin{proposition}\label{prop:commutator-forces-abelian}
Let $\mathbf H=(H,T)$ be an associative algebra object in $\Loc({}_\kk\Vect)$ with
$\operatorname{im}\Delta\subseteq T$, and let $\beta:=m-m\circ\tau_{H,H}$, so that
$\beta(a\otimes b)=[a,b]$.
\begin{enumerate}
  \item If $\beta$ is a locality morphism, then
        $\LB[x,y]\otimes\LB[x,y]\in T\cap(H^+\otimes H^+)$ for all $x,y\in\mathfrak g$.
  \item If $T\cap(H^+\otimes H^+)=\{0\}$, which by Lemma~\ref{lem:minimal-locality} is
        equivalent to $T=\operatorname{im}\Delta$, then $\beta$ is a locality morphism if
        and only if $\mathfrak g$ is abelian.
\end{enumerate}
\end{proposition}

\begin{proof}
Since $\mathbf H$ is an object of $\Loc({}_\kk\Vect)$ and $m$ is a locality morphism, $T$
is a $\tau_{H,H}$-invariant subspace closed under the product of $H\otimes H$. So
Lemma~\ref{lem:minimal-locality} applies, which justifies the equivalence stated in (2).

(1) Let $x,y\in\mathfrak g$ and $z:=\LB[x,y]$. Since $x$ and $y$ are primitive and
$\Delta$ is an algebra morphism,
\begin{equation}\label{x2y2bis}
  \Delta(x^2)=x^2\otimes1+2\,x\otimes x+1\otimes x^2,\qquad
  \Delta(y^2)=y^2\otimes1+2\,y\otimes y+1\otimes y^2 .
\end{equation}
Both elements lie in $\operatorname{im}\Delta\subseteq T$, hence
$u:=\varsigma\bigl(\Delta(x^2)\otimes\Delta(y^2)\bigr)\in T_{H\otimes H}$. Using
Sweedler notation \cite[Section 3]{MR1321145}, we obtain
\[
  (\beta\otimes\beta)(u)
  =\sum\,[x^2_{(1)},y^2_{(1)}]\otimes[x^2_{(2)},y^2_{(2)}] .
\]
By \eqref{x2y2bis}, this is a sum of nine terms $[a,b]\otimes[a',b']$, where $a\otimes a'$
runs through the three summands of $\Delta(x^2)$ and $b\otimes b'$ through those of
$\Delta(y^2)$. Since $[c,1]=0=[1,c]$ for all $c\in H$, a term vanishes as soon as one of
$a,a',b,b'$ equals $1$. The only remaining term comes from $a\otimes a'=2\,x\otimes x$ and
$b\otimes b'=2\,y\otimes y$, so
\[
  (\beta\otimes\beta)(u)=4\,[x,y]\otimes[x,y]=4\,z\otimes z .
\]
If $\beta$ is a locality morphism, then
$(\beta\otimes\beta)(T_{H\otimes H})\subseteq T$, so $4\,z\otimes z\in T$. Since
$\operatorname{char}(\kk)\neq2$ and $T$ is a subspace, $z\otimes z\in T$. Moreover
$z\in\mathfrak g\subseteq H^+$, so $z\otimes z\in H^+\otimes H^+$.

(2) If $\mathfrak g$ is abelian, then $H$, being generated by $\mathfrak g$, is
commutative. Hence $\beta=0$, and $(\beta\otimes\beta)(T_{H\otimes H})=\{0\}\subseteq T$.
Conversely, assume that $\beta$ is a locality morphism and that
$T\cap(H^+\otimes H^+)=\{0\}$. By (1), $z\otimes z=0$ for $z=\LB[x,y]$ with arbitrary
$x,y\in\mathfrak g$. Since the tensor product is taken over a field, $z=0$. Hence
$\mathfrak g$ is abelian.
\end{proof}

\begin{remark}
The assumption $T\cap(H^+\otimes H^+)=\{0\}$ in (2) cannot be dropped. Let
$T_\varepsilon:=\ker(\id_H\otimes\varepsilon-\varepsilon\otimes\id_H)$. It contains
$\operatorname{im}\Delta$ by the counit axiom and $1\otimes1=\Delta(1)$. It is
$\tau_{H,H}$-invariant, since the flip interchanges the two maps
$\id_H\otimes\varepsilon$ and $\varepsilon\otimes\id_H$. It is closed under the product
of $H\otimes H$, since both maps are algebra morphisms $H\otimes H\to H$. Thus
$(H,T_\varepsilon)$ is an associative algebra object in $\Loc({}_\kk\Vect)$. Moreover
$\varepsilon\circ\beta=0$, so $(\beta\otimes\beta)(T_{H\otimes H})\subseteq
H^+\otimes H^+\subseteq T_\varepsilon$. Hence $\beta$ is a locality morphism for every
$\mathfrak g$. By part (1), for non-abelian $\mathfrak g$ any such $T$ must meet
$H^+\otimes H^+$ nontrivially; $T_\varepsilon$ shows that this indeed happens.
\end{remark}

\begin{corollary}[The commutator need not be a locality morphism]
\label{thm:commutator-does-not-lift}
The ordinary commutator construction $(A,m)\mapsto\bigl(A,m-m\circ\tau_{A,A}\bigr)$
does not, in general, define a functor from associative algebra objects in
$\Loc({}_\kk\Vect)$ to locality Lie algebras.
\end{corollary}

\begin{proof}
Let $\mathfrak g$ be non-abelian, for instance the $2$-dimensional Lie algebra with basis
$x,y$ and bracket $\LB[x,y]=y$, and put $T:=\operatorname{im}\Delta$. Then
$\mathbf H=(H,T)$ is an associative algebra object in $\Loc({}_\kk\Vect)$:
\begin{itemize}
  \item $T$ is a subspace, since $\Delta$ is linear;
  \item $T$ is $\tau_{H,H}$-invariant, since $H$ is cocommutative;
  \item $T$ is closed under the product of $H\otimes H$, since
        $\Delta(a)\Delta(b)=\Delta(ab)$, so $m$ is a locality morphism;
  \item $\eta$ is a locality morphism, since $\eta(1)\otimes\eta(1)=1\otimes1=\Delta(1)$.
\end{itemize}
By \zcref{prop:commutator-forces-abelian} (2), applied with
$T=\operatorname{im}\Delta$, the commutator $\beta$ is not a locality morphism. So it does
not define a locality Lie algebra structure on $\mathbf H$.
\end{proof}

\addcontentsline{toc}{section}{References}
\bibliographystyle{arxiv}
\bibliography{localityv2}

\end{document}